\documentclass{amsart}
\usepackage[left=1.5in,right=1.5in,bottom=1in,top=1in]{geometry}
\usepackage[utf8]{inputenc}
\usepackage{amsmath,amsthm}
\usepackage{amsfonts,mathrsfs}
\usepackage{amssymb}
\usepackage{graphicx}
\usepackage{relsize}
\usepackage{setspace}
\usepackage[colorlinks,breaklinks=true]{hyperref}
\usepackage{xcolor,colortbl}
\usepackage{tikz-cd}
\usepackage{mathtools}
\usepackage{multirow,multicol}
\usepackage{enumitem}
\usepackage{comment,stmaryrd}

\usepackage[style = alphabetic, backend = bibtex, maxbibnames = 99]{biblatex}
\newcommand{\NN}{\mathbb{N}}
\newcommand{\ZZ}{\mathbb{Z}}

\newcommand{\fm}{\mathfrak{m}}

\newcommand{\dlim}{\varinjlim}

\newcommand{\vv}[1]{\mathbf{#1}}
\newcommand{\uu}{\mathbf{u}}

\DeclareMathOperator{\spec}{Spec}
\DeclareMathOperator{\sing}{Sing}
\DeclareMathOperator{\rank}{rank}
\DeclareMathOperator{\cft}{c}

\newcommand{\kk}{\Bbbk}
\newcommand{\dkr}{D_{\kk}(R)}

\newcommand{\psl}{\llbracket}
\newcommand{\psr}{\rrbracket}

\usepackage{xcolor}
\definecolor{nicered}{rgb}{0.6, 0, 0.1}
\definecolor{niceblue}{rgb}{0.06, 0.3, 0.57}
\definecolor{nicegreen}{rgb}{0.0, 0.71, 0.5}

\newcommand{\lpr}[2]{\left[#1 ~\%~#2 \right]}

\usepackage[textwidth=3.3 cm,textsize=small,shadow
]{todonotes}

\hypersetup{urlcolor = blue, citecolor = teal, linkcolor = teal}

\newtheorem{theorem}{Theorem}[subsection]
\newtheorem{lemma}[theorem]{Lemma}
\newtheorem{corollary}[theorem]{Corollary}
\newtheorem{prop}[theorem]{Proposition}

\theoremstyle{definition}
\newtheorem{example}[theorem]{Example}
\newtheorem{definition}[theorem]{Definition}
\newtheorem{rmk}[theorem]{Remark}
\newtheorem{notation}[theorem]{Notation}
\newtheorem{question}[theorem]{Question}

\newtheorem*{theorem-a*}{Theorem A}
\newtheorem*{theorem-b*}{Theorem B}
\newtheorem*{theorem-c*}{Theorem C}
\newtheorem*{notation*}{Notation}
\newtheorem*{diagonal-assumptions*}{Section \ref{diagsection} Assumptions}

\begin{document}

\title[Frobenius stability of local cohomology]{Frobenius stability and the $D$-module structure of local cohomology}
\author[Hunter]{Ryan E. Hunter}
\address{1460 Jayhawk Blvd, Lawrence, KS 66045}
\email{rehunter@ku.edu}

\author[Witt]{Emily E. Witt}
\address{1460 Jayhawk Blvd, Lawrence, KS 66045}
\email{witt@ku.edu}
\maketitle

\begin{abstract}
	Given an ideal $I$ of an $n$-dimensional polynomial or power series ring $R$ over a field $\kk$ of characteristic $p>0$, we study the Frobenius stable $\kk$-vector subspace of the top local cohomology module of $R/I$ with support in the ideal of $R$ generated by its indeterminates, focusing on the case that $I = (f)$ is a principal ideal.
	We concretely characterize its dimension for a diagonal polynomial $f$,  
	and then 
	exhibit a composition series for $H^1_{(f)}(R)$ as a module over the ring of $\kk$-linear differential operators, which is the correct length by work of  Katzman, Ma, Smirnov, and Zhang.
	After this, we assume that $f$  is a Frobenius forms; such polynomials have been shown to be the ``most singular'' forms in prime characteristic $p$ in a specific sense. We prove that outside a few exceptional cases, after localizing at any prime in the singular locus of the coordinate ring, the Frobenius stable subspace corresponding to such an $f$ is $0$. 
\end{abstract}

\section{Introduction}

The goal of this paper is to advance the understanding of Frobenius stability of local cohomology modules. Motivated by the question of what it says about deviation from smoothness in prime characteristic, we carry out investigations of the Frobenius stability of local cohomology with support in principal ideals generated by diagonal polynomials, and by Frobenius forms.

Given a polynomial or power series ring $R$ over a field $\kk$ of prime characteristic $p>0$, for every integer $i$ and ideal $I$ of $R$, the local cohomology module $H^i_I(R)$ has finite length as a module over the ring $\dkr$ of $\kk$-linear differential operators  \cite{HS93,L97}.  Each such module also carries a natural Frobenius action. 

Suppose that $\fm$ is the ideal of $R$ generated by its indeterminates, and that $n = \dim(R)$ and $d = \dim(A)$, where $A = R/I$.  
In the past decade, under certain hypotheses on $A$ including a restriction on the size of its singular locus, 
work of Katzman, Ma, Smirnov, and Zhang, and of Bitoun, establish close connections between the $\dkr$-module length of the local cohomology module $H_I^{n-d}(R)$ and the {Frobenius stable dimension} of $H^d_\fm(A)$
i.e., the $\kk$-vector space dimension of its so-called Frobenius stable subspace
\[
\bigcap_{e\geq 0} \kk\langle\, F^e(H^{n-d}_\fm(A))\,\rangle
\]
consisting of the elements of $H^{n-d}_\fm(A)$ in the span of the image under every iterate of Frobenius \cite{KMSZ,Bit20}.  In particular, a formula for the $\dkr$-module length of $H^d_I(R)$ is given in terms of the corresponding Frobenius stable dimension and the number of minimal primes of $I$ in the case that $A$ has an isolated singularity, and a similar statement--though now a bound rather than an equality--holds in the case that the singular locus of $A$ has dimension $1$.

Motivated by these relations, and potential extensions for more general choices of $A$, this paper is devoted to the explicit understanding, and interpretation, of the Frobenius stable dimension corresponding to two classes of hypersurfaces, i.e., that of $H^{n-1}_{\fm}(R/( f ) )$ when $f$ is either a diagonal polymomial, a $\kk$-linear combination of powers of the indeterminates of $R$, or a Frobenius form, a form of degree $p^e+1$, for some $e>0$, that lies in the $p^e$-th Frobenius power of $\fm$.

Section \ref{diagsection} focuses on the case that $f$ is diagonal.  First, we concretely characterize the Frobenius stable dimension as the number of solutions to an explicitly-defined
finite system of integer equations (cf.\,\,\cite[Theorem 6.3]{KMSZ} in the special case that $f$ defines a Fermat hypersurface). 

\begin{theorem-a*}[Corollary \ref{diagfstable}, Remarks \ref{FS-diag-dependence} and  \ref{coefficientsnot1}]\label{intro2}
	Assume that $\kk$ is perfect and that $n\geq 2$. For each $1 \leq i \leq n$, 
	fix $\alpha_i \in \kk^\times$ and an integer $d_i > 1$ that is not a multiple of $p$, and let
	\[
	f = \alpha_1 x_1^{d_1} + \cdots + \alpha_n x_n^{d_n} \in R = \kk[x_1, \ldots, x_n].  
	\]
	Then the Frobenius stable dimension of $H^{n-1}_\fm(R/(f))$ is precisely the number of solutions $(u_1, \ldots, u_n) \in \ZZ_{+}^n$ to the system of equations
	\[
	\begin{cases} \frac{u_1}{d_1}+\cdots+\frac{u_n}{d_n}=1, &\text{ and } \\  \frac{\lpr{u_1p^e}{d_1}}{d_1} +\cdots +\frac{\lpr{u_n p^e}{d_n}}{d_n} =1 &\text{ for } 1\leq e\leq r-1
	\end{cases}
	\]
	where $\lpr{a}{b}$ denotes the least positive integer congruent to $a$ modulo $b$, and $r$ is the least common multiple, over $1 \leq i \leq n$, of the order of $p$ modulo $d_i$. 
	
	In particular, $\sigma(H^{n-1}_\fm(R/(f)))$ depends only on the class of $p$ modulo $d_i$, $1 \leq i \leq n$. 
\end{theorem-a*}

Since $f$ defines an isolated singularity, this result determines the $\dkr$-module length of $H^{n-1}_{\fm}(R/(f))$ as the sum of the number of solutions in Theorem A and the number of coprime irreducible factors of $f$, which is $1$ when $n\geq 3$ since $f$ is irreducible (which, though surely well known, we record in Lemma \ref{factors}).  When $n=2$ so that $f = \alpha_1 x_1^{d_1} + \alpha_2 x_2^{d_2}$, then if $\kk$ is algebraically closed, the number of such factors is  the greatest common divisor $d$ of $d_1$ and $d_2$, and after showing the Frobenius stable dimension to be $d-1$ regardless of $p$, Theorem \ref{2var} computes the $D_\kk(R)$-module length in this case to be $2d-1$.

A key step in our method is to shift the perspective from studying Frobenius stable elements of $H^{n-1}_{\fm}(R/(f))$ to those of $H^n_{\fm}(R)$ under the ``$f^{p-1}$-skew Frobenius action'' $f^{p-1}F$ (see Lemma \ref{fp-1F}).  
This framework allows one to take advantage of the straightforward description of $H^n_{\fm}(R)$  as the $\kk$-span of the ``upside-down monomials'' $x_1^{-u_1}\cdots x_n^{-u_n}$, where $u_i > 0$ for each $1\leq i \leq n$.

In particular, when $f$ is diagonal, we use this perspective to explicitly construct a $\dkr$-module composition series of $H^1_{(f)}(R)$, which, to our knowledge, is the first of its kind to appear in the literature.  The result when $n=2$ appears as Theorem \ref{2var-filt}, and the following covers the more general setting.

\begin{theorem-b*}[{Theorem \ref{nvar-filt}}]\label{intro3}
Assume that $n\geq 3$ and adopt the notation of Theorem A. 
If $\uu = (u_1, \ldots, u_n) \in \ZZ_{+}^n$ satisfies the system of equations in Theorem A, define  \[L_{\uu}=\left(\bigcup_{e\in \NN}(x_1^{u_1},\ldots,x_n^{u_n})^{[p^{er}]}\cdot \frac{1}{f^{p^{er}}}\right)/R \subseteq R_f/R = H^1_{(f)}(R). \] 
If $\uu^{(1)},\ldots,\uu^{(t)}$ is a complete list of solutions to the system, then 
\begin{equation*}
	0 \subsetneq \bigcap_{i=1}^t L_{\uu^{(i)}} \subsetneq \bigcap_{i=1}^{t-1}L_{\uu^{(i)}} \subsetneq \cdots \subsetneq L_{\uu^{(1)}} \subsetneq H^1_{(f)}(R)
\end{equation*}
is a maximal $\dkr$-module filtration of $H^1_{(f)}(R)$. 
\end{theorem-b*}

In Section 
\ref{frobformsec}, we study   Frobenius stability of local cohomology corresponding to a principal ideal generated by a Frobenius form $f \in R = \kk[x_1, \ldots, x_n]$.
Frobenius forms are the class of homogeneous polynomials in characteristic $p$ that are as singular as possible with respect to the {$F$-pure threshold} \cite{KKPetc}, and the hypersurfaces they determine have been shown to  exhibit other extremal behavior \cite{MR4302160,BROSOWSKY2024376,Page_Ryan_Smith_2026}. 

We prove that outside a small number of explicitly-identified exceptional cases, nondegenerate Frobenius forms---those that cannot be written in fewer than $n$ variables under a projective change of coordinates---are also extremal with respect to this Frobenius stability.

\begin{theorem-c*}[{Theorem \ref{frobformgeq4}}]\label{intro4}
Suppose that $f$ is a nondegenerate Frobenius form of degree $p^e+1$ in $n \geq 4$ variables over a field.  
Then for any $P\in \sing(f)$, the Frobenius stable $(R_P/PR_P)$-vector subspace of 
\[
H^{n-1-\dim(R/P)}_{P\widehat{R_P}}(\widehat{R_P/(f)})
\]
is zero.
\end{theorem-c*}
What's more, we precisely determine the Frobenius forms in fewer than four variables, and corresponding primes of the singular locus, for which the conclusion of Theorem \ref{intro4} fails.

\vspace{.2cm}

Throughout this paper, we adopt the following notation.  

\begin{notation*}
We use $\kk$ to denote a field of characteristic $p>0$, and reserve $R$ for a polynomial or power series ring over $\kk$, while $A$ is an arbitrary ring containing $\kk$. 
We use $\fm$ to denote the ideal of $R$ generated by its indeterminates.

\end{notation*}

\section{Preliminaries}
\subsection{$D$-modules, $F$-modules, and $A\{\phi\}$-modules}

The noncommutative ring $D_\kk(A)$ of \emph{$\kk$-linear differential operators} on $A$ is defined inductively as follows: 
Let $D_\kk^0(A)$ be the subset of $\text{End}_\kk(A)$ consisting of the maps given by multiplication by an element of $A$, and given a positive integer $t$, $D^t_\kk(A)$ consist of the $\xi\in\text{End}_{\kk}(A)$ for which the commutator $[\xi,g]=\xi g-g\xi$ lies in $D^{t-1}_\kk(A)$ for all $g\in A$.
Then \[D_\kk(A)=\bigcup_{t\geq 0} D^t_\kk(A).\]
Herein, by a \emph{$D_\kk(A)$-module}, we always mean a left $D_\kk(A)$-module.

When $R=\kk[x_1,\ldots,x_n]$, $\dkr$ is generated over $R$ as a $\kk$-algebra by the \emph{divided power operators} $\frac{1}{p^t!}\frac{\partial^{p^t}}{\partial x_i^{p^t}}$, where $1\leq i \leq n$ and $t\geq 0$ \cite[Example 5.3(d)]{L97}. 
When $R$ is a polynomial or power series ring over $\kk$ and $\kk$ is perfect, then $\dkr$ can be identified with $\bigcup_{t\geq 1} \text{Hom}_{R^{p^t}}(R,R)$.
We often use this identification.

Following the notation of \cite{L97}, we use $R'$ to denote the $R$-bimodule which as an additive group is $R$ but with multiplication given by $r\cdot r' = r'\cdot r^p$ for all $r\in R$ and $r'\in R'$.
Moreover, given an $R$-module $M$, $F(M)$ is the image of the Peskine-Szpiro functor from the category of $R$-modules to itself; i.e., $F(M)= R'\otimes_R M$. 

Given an $R$-module $M$ and a positive integer $e$, a pair $(M,\theta)$ is called an \emph{$F^e$-module} if  $\theta:M\to F^e(M)$ is an $R$-module isomorphism, referred to as the \emph{structure isomorphism}. An \emph{$F$-module} is an $F^1$-module.  In cases when the underlying ring may not be obvious, we write \emph{$F^e_R$-module} to avoid confusion.

If $M$ is any $R$-module and $\beta:M\to F^e(M)$ is an injective $R$-module homomorphism, then the direct limit along either row in the following diagram is an $F^e$-module, with structure isomorphism induced functorially by the limit \cite[Definition 1.9]{L97}.
\begin{equation*}
\begin{tikzcd}
M \arrow[r, "\beta"] \arrow[d, "\beta"]  & F^e(M) \arrow[r, "F^e(\beta)"] \arrow[d, "F^e(\beta)"] & F^{2e}(M) \arrow[r, "F^{2e}(\beta)"] \arrow[d, "F^{2e}(\beta)"] & \cdots\\
F^e(M) \arrow[r, "F^e(\beta)"] & F^{2e}(M) \arrow[r, "F^{2e}(\beta)"] & F^{3e}(M) \arrow[r, "F^{3e}(\beta)"] & \cdots
\end{tikzcd}
\end{equation*}
In this case, $M$ is called a \emph{root} of the corresponding $F^e$-module.  An $F^e$-module is called \emph{F-finite} if it can be attained by a root that is a finitely generated $R$-module. 


The category of $\dkr$-modules, as a subcategory of the category of $R$-modules, is closed under localizations, direct sums, and quotients.
As such, for any integer $i$ and any ideal $I$ of $R$, the local cohomology module $H^i_I(R)$ enjoys a natural $\dkr$-module structure.
On the other hand, Lyubeznik showed that these modules also have natural $F$-finite $F$-module structure \cite[Proposition 2.10]{L97}.
While only stated in the case that $e=1$, his proofs show that in general, every $F^e$-module has a naturally induced $\dkr$-module structure \cite[p.\,116]{L97}.
Moreover, the natural $\dkr$-module structure on a given local cohomology module is induced by its natural $F$-module structure \cite[Example 5.2.(c)]{L97}.

The work herein also concerns modules with a so-called \emph{Frobenius action}.
Given a $\kk$-algebra $A$, an \emph{$A\{\phi\}$-module} is a pair $(M,\phi)$, where $M$ is an $A$-module and $\phi:M\to M$ is an additive map such that $\phi(au)=a^p\phi(u)$ for all $a\in A$ and $u\in M$.
Such a map $\phi$ is called a \emph{Frobenius action on $M$}. 
In the literature, a Frobenius action is also sometimes called a \emph{$p$-linear structure}.

When $A$ is considered as a module over itself, the $p^{\text{th}}$-power map sending $a\mapsto a^p$ is an example of a Frobenius action. 
The $p^{\text{th}}$-power map on a localization or quotient of $A$ is also a Frobenius action. 
Since, given $i \in \ZZ$ and an ideal $I$ of $R$, $H^i_I(A)$ can be obtained as a quotient of a submodule of a direct sums of localizations of $A$, it has an induced Frobenius action, which we call the \emph{natural} Frobenius action on $H^i_I(A)$.
We reserve ``$F$'' to denote the $p^\text{th}$-power map, while  $\phi$ often denotes an arbitrary Frobenius action.

Given an $A\{\phi\}$-module $(M, \phi)$, $M_s$ denotes the \emph{$\phi$-stable $\kk$-vector subspace}
\[
M_s = \bigcap_{e\geq 0} \kk\langle \phi^e(M)\rangle
\]
of $M$; i.e., $M_s$ consists of all elements of $M$ in the span of the image of every iteration of $\varphi$.  
When $\kk$ is perfect, $M_s$ is simply the intersection over all $\phi^e(M)$.

When $\phi=F$ is the natural Frobenius action, we call 
$M_s$ the \emph{Frobenius stable subspace} of $M$, and  
\[
\sigma(M) = \dim_\kk(M_s)\]
the \emph{Frobenius stable dimension of M}.
Results of Hartshorne and Speiser, and of Lyubeznik, say that $\dim_\kk(M_s)$ is finite whenever $M$ is Noetherian or Artinian as an $A$-module (see \cite[Theorem 1.12]{HS77}, \cite[Proposition 4.9]{L97}). 


\subsection{Non-$F$-rationality and $D$-module length}
\numberwithin{equation}{subsection}
If $A=R/I$ has dimension $d$, the top local cohomology module $H^d_\fm(A)$ has a submodule $0^*_{H^d_\fm(A)}$ called the \emph{tight closure} of the zero submodule. 
In our setting, we take as definition that $A$ is \emph{F-rational} if $0^*_{H^d_\fm(A)}=0$; the definition of tight closure is not required herein, though the following properties of $0^*_{H^d_\fm(A)}$ will be called upon.

\begin{rmk}\label{tcprops}
Suppose that $I$ is an ideal of $R$ such that $A=R/I$ is reduced and equidimensional of dimension $d\geq 1$.
\begin{enumerate}[ref={\ref{tcprops}(\arabic*)},itemsep = -1pt,topsep = 1pt,leftmargin=1cm]
\item\label{tcprops:1} The Frobenius stable subspace $H^d_\fm(A)_s$ is contained in $0^*_{H^d_\fm(A)}$ \cite[Lemma 4.2]{KMSZ}. 
The same statement holds if we replace $A$ by any localization or completion of $A$ at a prime ideal.
Thus, if $P$ is an $F$-rational point of $A$, then 
\[\sigma(H^{\dim(A_P)}_{PA_P}(A_P))=\sigma(H^{\dim(\widehat{A_P})}_{P\widehat{A_P}}(\widehat{A_P}))=0.\]
\item\label{tcprops:2} The property of being $F$-rational is preserved under localization \cite[Theorem 4.14]{MaPol}, so the collection of non-$F$-rational primes form a closed locus in $\spec(A)$.
\item\label{tcprops:3} The non-$F$-rational locus of $A$ is contained in the singular locus of $A$ \cite[Theorem 4.6]{MaPol}. 
\end{enumerate}
\end{rmk}

Much of the work in this paper is motivated by results
relating the length of the local cohomology of $R$ with support in an ideal $I$, as a module over the ring of differential operators $D_{\kk}(R)$, to the Frobenius stable dimension of the local cohomology of $R/I$ with support in the maximal ideal of $R$.

\begin{rmk}[{\cite[Theorems 4.3 and 4.8]{KMSZ}}]\label{dlbound}
Katzman, Ma, Smirnov, and Zhang use the facts in Remark \ref{tcprops} to relate the length of a local cohomology module of $R$ as a $D_{\kk}(R)$-module to its Frobenius stable dimension:  Let $I$ be an ideal of $R$ such that $A=R/I$ is equidimensional of dimension $d\geq 1$, and let $c$ denote the number of minimal primes of $I$.  

\begin{enumerate}[ref={\ref{dlbound}(\arabic*)},itemsep = -1pt,topsep = 1pt,leftmargin=1cm]
	\item \label{dlb:1} If $\fm$ is the only non-$F$-rational point of $A$, then 
\[ \ell_{\dkr}(H^{n-d}_I(R)) = c+\sigma(H^d_\fm(A)).\]
\item \label{dlb:2}  Suppose that the non-$F$-rational locus $\Lambda$ of $A$ has dimension at most $1$.  If $R$ is a polynomial ring over $\kk$, $I$ is homogeneous, and $\dim(A)\geq 2$, then
\[ \ell_{\dkr}(H^{n-d}_I(R)) \leq c+\sigma(H^d_\fm(A))+\sum_{\substack{P\in \Lambda\\\\ \dim(R/P)=1}} \sigma(H^{d-1}_{P\widehat{A_P}}(\widehat{A_P}))\]
where $\sigma(H^{d-1}_{P\widehat{A_P}}(\widehat{A_P}))$ is the dimension 
of $H^{d-1}_{P\widehat{A_P}}(\widehat{A_P})$ as an  $(R_P/PR_P)$-vector space. 
\end{enumerate}

In \emph{loc.\,cit.}, the question of whether a similar bound to (2) holds in the power series setting, or without the restriction on the dimension of the non-$F$-rational locus, is posed \cite[p.\,8563]{KMSZ}.
The main obstruction to generalizing their proof is the following fact:  Given a regular local ring $(S,\mathfrak{n})$ of positive characteristic, while injective as an $S$-module, the injective hull of the residue field $E_S(S/\mathfrak{n})$ is \emph{not} an injective object in the category of $F_S$-modules \cite[Example 4.8]{Ma14}.
\end{rmk}

The statement in Remark  \ref{dlb:2} incites the natural question of whether an analogous statement holds when the non-$F$-rational locus is larger.

\begin{question}\label{dlquestion}
Suppose that $I$ is an ideal of $R$ such that $A=R/I$ is equidimensional of dimension $d\geq 1$.
If $c$ denotes the number of minimal primes of $I$, and $\Lambda$ denotes the non-$F$-rational locus of $A$, then must the following inequality hold?
\begin{equation*}
\ell_{\dkr}(H^{n-d}_I(R)) \leq c+ \sigma(H^{d}_\fm(A)) +\sum_{\substack{P\in \Lambda \\\\ \dim(R/P)\geq 1}} \sigma(H^{d-\dim(R/P)}_{P\widehat{A_P}}(\widehat{A_P}))
\end{equation*}
Again, in the final sum, $\sigma$ represents the $(R_P/PR_P)$-dimension, not the $\kk$-dimension.
\end{question}


An affirmative answer to Question \ref{dlquestion} gives the bound
\[
\ell_{\dkr}(R_f) \leq c-1+\sum_{\substack{P\in \Lambda\\\\ \dim(R/P)\geq 1}} \sigma(H^{n-1-\dim(R/P)}_{P\widehat{R/(f)}_P}(\widehat{R/(f)}_P))
\]
via the short exact sequence $0\to R\to R_f \to H^1_{(f)}(R)\to 0$, since $R$ is a simple $\dkr$-module.
Although \` Alvarez-Montaner, Blickle, and Lyubeznik showed that $R_f$ is a cyclic $\dkr$-module (generated by $1/f$) \cite[Theorem 4.1]{AMBL05}, this suggests that other elements may fail to generate all of $R_f$ as a $\dkr$-module.
We discuss this more in Section \ref{exppropersub}, after discussing a systematic approach for computing the $\sigma$ values appearing in Question \ref{dlquestion}.


\section{More on Frobenius actions}

In this section, we record some observations that will aid in understanding the Frobenius stable subspaces of local cohomology modules.

\begin{lemma}\label{deg0}
Fix a grading on a polynomial ring $R$ over $\kk$.  Consider a homogeneous ideal $I$ of $R$, and let $A = R/I$.  
 For any $i\in \ZZ$, the natural Frobenius action on $H^i_\fm(A)$ is homogeneous of degree $p$, i.e.,  \[F([H^i_\fm(A)]_d)\subseteq [H^i_\fm(A)]_{pd}.\] 
As a consequence, $H^i_\fm(A)_s\subseteq [H^i_\fm(A)]_0$.  
\end{lemma}
\begin{proof}
The $p$-th power map on $A$ is homogeneous of degree $p$.
A localization of $A$ at a subset of the images of the variables of $R$ is naturally graded, and the induced map on each localization  respects the grading.
Since the maps in the \v{C}ech-like complex defining local cohomology are homogeneous of degree zero and commute with the natural Frobenius action on the localizations of $A$, the natural Frobenius action on each $H^i_\fm(A)$ is also homogeneous of degree $p$.

Suppose now that $\mu \in H^i_\fm(A)_s$ and write $\mu$ as a finite sum $\sum \mu_j$, where each $\mu_j$ is homogeneous of degree $j$ and nonzero.
By definition, $\mu$ is in the $\kk$-span of the image of $F^t$ for all $t\geq 1$.
That is, there exists elements $\xi_1,\ldots,\xi_r\in H^i_\fm(A)$ and  $\alpha_1,\ldots,\alpha_r \in \kk^\ast$ such that 
\[\mu = \alpha_1 F^t(\xi_1)+\cdots +\alpha_r F^t(\xi_r).\]
Since elements of $\kk$ necessarily have degree 0, 
\[\mu_j = \alpha_1 F^t(\xi_{1,j/p^t}) +\cdots \alpha_r F^t(\xi_{r,j/p^t}),\]
where $\xi_{i,j/p^t}$ is the degree $j/p^t$ summand of $\xi_i$.
Hence if $\mu_j\neq 0$ for some $j\neq 0$,   $[H^i_\fm(A)]_{j/p^t}$ is nonzero for every $t\geq 1$. 
This is a contradiction, since the degree of any homogeneous element of $H^i_\fm(A)$ is a $\ZZ$-linear combination of the degrees of the inteterminates, so that $H^i_\fm(A)$ is discretely graded, and in particular, if $j > j'$ and  $[H^i_\fm(A)]_j$ and $[H^i_\fm(A)]_{j'}$ are nonzero, then $j - j'$ must be at least by the minimum value among the postive degrees of the variables.
\end{proof}

\begin{rmk}[{\cite[Lemma~4.1]{KMSZ}}]\label{aphises} 
	If $0 \to L \to M \to N \to 0$ is a short exact sequence of Artinian $R\{\phi\}$-modules, then restricting the maps induces an exact sequence of finite dimensional $\kk$-vector spaces of the form $0\to L_s\to M_s\to N_s$.
\end{rmk}

If $(M, \phi)$ is an $A\{\phi\}$-module and $a\in A$, then $a\phi$ is also a Frobenius action on $M$.
If $\phi=F$ is the natural Frobenius action, we call an action obtained in this manner a \emph{skew Frobenius action}, or more specifically, the \emph{$a$-skew Frobenius action} on $M$.  
In this case, we decorate the notation for the associated Frobenius stable subspace and Frobenius stable dimension with the subscript ``$a$'', i.e., we write 
\[M_{s,a} =\bigcap_{e> 0} \kk\left \langle (aF)^e(M)\right\rangle ~\text{and}~ \sigma_a(M)=\dim_{\kk}M_{s,a}.\]
We call $\sigma_a(M)$ the \emph{$a$-skew Frobenius stable dimension of M}.

Given $f\in R$, consider the short exact sequence $0\to R \stackrel{\cdot f}{\to} R \to A \to 0$, where  $A=R/(f)$.
Since $F(fr)=f^p F(r)$ for any $r\in R$, the following diagram commutes:
\begin{equation}\label{newdiagram}
\begin{tikzcd}
0 \arrow[r] & R \arrow[r, "\cdot f"] \arrow[d, "f^{p-1}F"] & R \arrow[r] \arrow[d, "F"] & A \arrow[r] \arrow[d, "F"] &  0 \\
		0 \arrow[r] & R \arrow[r, "\cdot f"] & R\arrow[r] & A\arrow[r] &  0
\end{tikzcd}
\end{equation}
The short exact sequence induces a long exact sequence in local cohomology with support in $\fm$, whose nonzero portion constitutes the rows of the following diagram:
\begin{equation}\label{diagram}
	\begin{tikzcd}
		0 \arrow[r] & H^{n-1}_{\fm}(A) \arrow[r] \arrow[d, "F"] & H^n_{\fm}(R) \arrow[r, "\cdot f"] \arrow[d, "f^{p-1}F"] & H^n_{\fm}(R) \arrow[r] \arrow[d, "F"] &  0 \\
		0 \arrow[r] & H^{n-1}_{\fm}(A) \arrow[r] & H^n_{\fm}(R) \arrow[r, "\cdot f"] & H^n_{\fm}(R) \arrow[r] &  0
	\end{tikzcd}
\end{equation}
Moreover, the vertical maps in \eqref{diagram} are induced by those in \eqref{newdiagram}.

\begin{lemma}\label{fp-1F}
	Given $f \in R $, let $A=R/(f)$.
	Then $H^{n-1}_\fm(A)_s$ and $H^n_\fm(R)_{s,f^{p-1}}$ are isomorphic $\kk$-vector spaces, so that $\sigma(H^{n-1}_{\fm}(A)) = \sigma_{f^{p-1}}(H^n_\fm(R))$. 
\end{lemma}
\begin{proof}
Since each of $(H^{n-1}_{\fm}(A),F)$, $(H^{n}_{\fm}(R),f^{p-1}F)$, and $(H^n_{\fm}(R),F)$ is an Artinian $R\{\phi\}$-module, Remark \ref{aphises} applied to the first row of \eqref{diagram} yields an exact sequence of $\kk$-vector spaces
\[
0 \to  H^{n-1}_{\fm}(A)_s \to 
H^n_{\fm}(R)_{s, f^p-1} \to H^n_{\fm}(R)_{s}.
\]
Since $R$ is regular, hence $F$-rational, $H^n_{\fm}(R)_s=0$ by Remark \ref{tcprops}, and the claim follows. 
\end{proof}

For any $P\in \spec(R)$, the short exact sequence $0\to \widehat{R_P} \stackrel{\cdot f}{\to} \widehat{R_P} \to \widehat{A_P} \to 0$ is also exact.
This induces a long exact sequence of local cohomology with support in $P\widehat{R_P}$.
Following the same logic, Lemma \ref{fp-1F} holds if each $A$ is replaced by an $\widehat{A_P}$, each $R$ by a $\widehat{R_P}$, each $\fm$ by a $P\widehat{R_P}$, and each $n$ by a $\dim(R/P)$.

\begin{lemma}\label{skewdegf}
Fix a grading on $R=\kk[x_1,\ldots,x_n]$ such that $\deg(x_i) \geq 0$ for all $1 \leq i \leq n$, and $\deg(x_j) >0$ for some $1 \leq j \leq n$.  If $f \in R$ is homogeneous, then \[H^n_\fm(R)_{s,f^{p-1}}\subseteq [ H^n_\fm(R)]_{-\deg(f)}.\]
\end{lemma}
\begin{proof}
Note that \eqref{diagram} induces the commutative diagram
\begin{equation*}
\begin{tikzcd}
0 \arrow[r] & \left[H^{n-1}_\fm(A)\right]_0 \arrow[r] \arrow[d, "F"] & \left[H^n_\fm(R)\right]_{-\deg(f)} \arrow[r, "\cdot f"] \arrow[d, "f^{p-1}F"] & \left[H^n_\fm(R)\right]_0 \arrow[r] \arrow[d, "F"] &  0\\
0 \arrow[r] & \left[H^{n-1}_\fm(A)\right]_0 \arrow[r] & \left[H^n_\fm(R)\right]_{-\deg(f)} \arrow[r, "\cdot f"] & \left[H^n_\fm(R)\right]_0 \arrow[r] & 0
\end{tikzcd}
\end{equation*}
of $\kk$-vector spaces.
The assumptions on the degrees of the variables imples that $[H^n_\fm(R)]_0=0$, so that  $[H^{n-1}_\fm(A)]_{0}$ and $[H^n_\fm(R)]_{-\deg(f)}$ must be isomorphic vector spaces. 
Since by Lemma \ref{deg0}, $(H^{n-1}_\fm(A))_s \subseteq [H^{n-1}_\fm(A)]_0$, the claim follows. 
\end{proof}

\begin{rmk}\label{monomialexample}
Consider the case that $\kk$ is perfect and $f=x^{\vv{u}} = x_1^{u_1}\cdots x_n^{u_n}\in R=\kk[x_1,\ldots,x_n]$ is a monomial, with $u_i\geq 1$ for each $1\leq i\leq n$.
Then the Frobenius stable dimension of $H^{n-1}_\fm(R/(f))$ is 1.
Calling on Lemma \ref{fp-1F}, $\sigma(H^{n-1}_\fm(R/(f))) \geq 1$ since $x^{-\vv{u}}$ is a nonzero element of $H^n_\fm(R)$, and
\[ f^{p-1}F(x^{-\vv{u}}) = \frac{x_1^{(p-1)u_1}\cdots x_n^{(p-1)u_n}}{x_1^{pu_1}\cdots x_n^{pu_n}} = x^{-\vv{u}},\]
so $x^{-\vv{u}}$ is in the image of every iterate of the $f^{p-1}$-skew Frobenius map.

Moreover, suppose that $x^{-\vv{v}}\in H^n_\fm(R)$, and in light of Lemma \ref{skewdegf}, assume that $\sum \limits_{i=1}^n v_i = \sum \limits_{i=1}^n u_i$, but $\vv{v} \in \ZZ_+^n$ is distinct fron $\vv{u}$. 	Then $v_i<u_i$ for some $1\leq i \leq n$.
Fix an integer $e\geq 1$ for which $(p^e-1)u_i>p^e v_i$, so that
\[
(f^{p-1}F)^e (x^{-\vv{v}}) = \frac{x_1^{(p^e-1)u_1}\cdots x_i^{(p^e-1)u_i}\cdots x_n^{(p^e-1)u_n}}{x_1^{p^ev_1} \cdots x_i^{p^ev_i}\cdots x_n^{p^e v_n}} = 0.\]
Since the graded component of $H^n_\fm(R)$ containing $x^{-\vv{u}}$ is a finite dimensional $\kk$-vector space, it splits as the direct sum of the $f^{p-1}$-skew Frobenius stable subspace as the nilpotent subspace under this action \cite[Lemma 3.3]{MR1654786}.
Hence,
\begin{align*}
[H^n_\fm(R)]_{-(u_1+\cdots +u_n)} &=([H^n_{\fm}(R)]_{-(u_1+\cdots +u_n)})_{s,f^{p-1}}\oplus ([H^n_{\fm}(R)]_{-(u_1+\cdots +u_n)})_{\text{nil}}\\
&= H^n_\fm(R)_{s,f^{p-1}} \oplus ([H^n_{\fm}(R)]_{-(u_1+\cdots +u_n)})_{\text{nil}} \\
& \supseteq \kk\langle x^{-\vv{u}}\rangle \oplus \kk\langle x^{-\vv{v}}~|~\textstyle\sum v_i =\textstyle\sum u_i,~\vv{v}\neq \vv{u}\rangle\\
&= [H^n_{\fm}(R)]_{-(u_1+\cdots +u_n)},
\end{align*}
where the equality on the second line comes from Lemma \ref{skewdegf}.
Hence, the containment on the third line must be an equality, and the claim follows.
\end{rmk}

\begin{rmk}\label{projequiv}
If $R$ is a polynomial ring over $\kk$ and $f, g \in R$ are projectively equivalent, then the projective change of coordinates on $R$ sending $f$ to $g$ induces a $\kk$-vector space automorphism $\varphi$ on $H^n_\fm(R)$.
This implies that if $\mu \in H^n_\fm(R)$ is $f^{p-1}$-skew Frobenius stable, then $\varphi(\mu)$ is $g^{p-1}$-skew Frobenius stable.
Thus, 
\[
\sigma_{f^{p-1}}(H^n_\fm(R)) = \sigma_{g^{p-1}}(H^n_\fm(R)).
\]
Further, if $P\in\sing(f)$, then the image $Q$ of $P$ under the projective change of coordinates is in the singular locus of $g$, and \[\sigma_{f^{p-1}}(H^{\dim(\widehat{R_P})}_{P\widehat{R_P}}(\widehat{R_P}))=\sigma_{g^{p-1}}(H^{\dim(\widehat{R_Q})}_{Q\widehat{R_Q}}(\widehat{R_Q})).\]
\end{rmk}

\section{Diagonal Polynomials}\label{diagsection}
In this section we study \emph{diagonal polynomials}, i.e., polynomials of the form 
\[ f = \alpha_1 x_1^{d_1}+\cdots + \alpha_n x_n^{d_n}\]
where for $1\leq i \leq n$, $\alpha_i \in \kk^\times$. 
We restrict to the case that each $d_i \geq 2$ and that $p$ does not divide any $d_i$, so that $f$ defines as isolated singularity at the origin.

The first goal of this section is to fully characterize the $\dkr$-module length of $H^1_{(f)}(R)$ when $\kk$ is algebraically closed. 
By \cite[Theorem 4.3]{KMSZ} it suffices to understand the Frobenius stable dimension of $H^{n-1}_\fm(R/(f))$, and
count the number of pairwise coprime irreducible factors of $f$
 (see Corollary \ref{diagfstable} and Lemma \ref{factors}, respectively). 
Our second goal is to give an explicit composition series for $H^1_{(f)}(R)$. 
Such a composition series is described in terms of a basis for the $f^{p-1}$-skew Frobenius stable subspace of $H^n_\fm(R)$ in Theorem \ref{2var-filt} when $n=2$, and in Theorem \ref{nvar-filt} when $n\geq 3$. 

The fact that a linear change of coordinates can be applied to make all coeffecients of a diagonal polynomial equal $1$ justifies the form of $f$ assumed throughout this section. 

\begin{diagonal-assumptions*}\label{standardhyp}
For $1 \leq i \leq n$, fix integers $d_i\geq 2$ such that 
$p \nmid d_i$.  Let
 \[f=\sum_{i=1}^n x_i^{d_i} \in R = \kk[x_1,\ldots,x_n]\] 
where $\kk$ is perfect, and fix the grading on $R$ given by \[ \deg(x_i) = \frac{1}{d_i} \text{ for all } 1 \leq i \leq n, \] so that $f$ is homogeneous of degree $1$, and endow each of the $R$-modules $H^{n-1}_\fm(R/(f))$ and $H^n_\fm(R)$ with the induced grading. 

Given a vector $\vv{u}\in \ZZ_+^n$, its components are denoted $(u_1,\ldots,u_n)$. 
Let $x^{\vv{u}}$ denote the monomial $x_1^{u_1}\cdots x_n^{u_n}$ of $R$, let $\deg(\vv{u}) = \deg(x^{\vv{u}})$, and let $\Delta_{\vv{u}}$ denote the ideal of $R$ generated by $x_1^{u_1},\ldots,x_n^{u_n}$.
Moreover, let $\vv{d}=(d_1, \ldots, d_n) \in \ZZ_+^n$.

For integers $a$ and $b>0$, $\lpr{a}{b}$ denotes the least \emph{positive} integer congruent to $a$ modulo $b$. 
When $\vv{a}$ and $\vv{b}$ are vectors in $\ZZ_+^n$, $\lpr{\vv{a}}{\vv{b}}$ denotes the vector whose $i^{\text{th}}$ coordinate is $\lpr{a_i}{b_i}$.
\end{diagonal-assumptions*}

Though the factorization of diagonal polynomials is well understood, we include a short justification for completeness. 

\begin{lemma}\label{factors}
If $n\geq 3$, then $f$ is irreducible.
If $n=2$, then $f$ has coprime irreducible factors, and if $\kk$ is algebraically closed, then 
\[
f = \prod_{i=1}^d (x_1^{d_1/d}-\omega_i x_2^{d_2/d}) 
\]
where $d = \gcd(d_1, d_2)$ and $\omega_1, \ldots \omega_d$ are the distinct $d^{\textup{th}}$ roots of $-1$ in $\kk$.  
\end{lemma}
\begin{proof}
First assume that $n=2$ and $\kk=\overline{\kk}$. 
To see that each $x_1^{d_1/d}-\omega_i x_2^{d_2/d}$ is irreducible, via a change of coordinates, it is sufficient to show that $z=x_1^{d_1}+x_2^{d_2}$ is irreducible whenever $d_1$ and $d_2$ are coprime.
Suppose such a $z$ factors non-trivially as $gh$, so that $0<\deg(g),\deg(h)<\deg(z) =1$.
Given a rational number $0<q<1$, there is at most one monomial of degree $q$ in $R$:
if $\deg(x_1^ax_2^b) = \deg(x_1^{a'} x_2^{b'})=q$ with $0<a,a'<d_1$ and $0<b,b'<d_2$, then $d_2(a-a') = d_1(b'-b)$.
So, $d_1$ divides $a-a'$, and hence $a=a'$, so $b=b'$ as well. 
Hence, any nontrivial factorization of $f$ must be a factorization into monomials, contradicting the fact that $f$ is not a monomial.

Notice that these irreducible factors are pairwise relatively prime since $\omega_i \neq \omega_j$ when $i\neq j$. 
Moreover, if $\kk\neq \overline{\kk}$, though we may not have this factorization, we conclude that the irreducible factors of $f$ are pairwise coprime by viewing $f$ as an element of $\overline{\kk}[x_1,x_2]$.	
	
Next, assume that $n=3$.  We can check the irreducibility of $f=x_1^{d_1}+x_2^{d_2}+x_3^{d_3}$ as an element of $\kk[x_1,x_2][x_3]$ by Eisenstein's criterion.
Indeed, one can select an irreducible factor of $x_1^{d_1}+x_2^{d_2}$ whose square does not divide $x_1^{d_1}+x_2^{d_2}$ since the above work shows that all the irreducible factors of $x_1^{d_1}+x_2^{d_2}$ are pairwise coprime.
When $n\geq 4$, $f=x_1^{d_1}+\cdots+x_n^{d_n}$ is irreducible by considering it as an element of $\kk[x_1,\ldots,x_{n-1}][x_n]$, and applying Eisenstein's criterion and induction.
\end{proof}

\subsection{The $f^{p-1}$-skew Frobenius action on $H^n_\fm(R)$}

We turn to understanding the Frobenius stable dimension of  $H^{n-1}_\fm(R/(f))$.  To do so, we characterize
the $f^{p-1}$-skew Frobenius stable subspace of $H^n_\fm(R)$, whose dimension over $\kk$ coincides with this number by Lemma \ref{fp-1F}. 

Indeed, we provide a complete description of the $f^{p-1}$-skew Frobenius action on $[H^n_\fm(R)]_{-1}$, calling upon the fact that any $(f^{p-1}F)$-stable element of $H^n_\fm(R)$ necessarily has degree $-1$ (see Lemma \ref{skewdegf}).
Theorem \ref{diagfstable} characterizes the Frobenius stable dimension of $H^{n-1}_\fm(R/(f)$, which equals $\sigma_{f^{p-1}}(H^n_\fm(R))$, as the number of $n$-tuples of positive integers satisfying a concrete, finite system of equations.

The following lemma describes the image of $H^n_\fm(R)$ under an iterate of $f^{p-1}F$. 

\begin{theorem}\label{diagfp-1Faction}
Fix an integer $e\geq 1$ and $\uu\in \ZZ^n_+$ of degree $1$, and for $1\leq j \leq n$, let $r_j = (p^eu_j - \lpr{p^e u_j}{d_j})/d_j$, the greatest integer less than $p^eu_j/d_j$.  Then
\[(f^{p-1}F)^e(x^{-\uu}) = \binom{p^e-1}{r_1,\ldots,r_n} x^{-\lpr{p^e \uu}{\vv{d}}}.\]
Moreover, $(f^{p-1}F)^e(x^{-\uu}) \neq 0$ if and only if $\deg(\lpr{p^t \uu}{\vv{d}}) = 1$ for all $0\leq t \leq e$.
\end{theorem}
\begin{proof}
First we will establish the formula for $(f^{p-1}F)^e(x^{-\vv{u}})$.  Expanding $f^{p^e-1}$ via the multinomial theorem, and then multiplying by $F^e(x^{-\vv{u}}) = x^{-p^e\vv{u}}$, we see that 
\begin{equation*} 
f^{p^e-1}F(x^{-\vv{u}}) = \sum_{\substack{i_1+\cdots +i_n=p-1\\i_j\geq 0~\forall j}}\binom{p^e-1}{i_1,\ldots,i_n}x_1^{d_1i_1-p^e u_1}\cdots x_n^{d_ni_n-p^e u_n}.
\end{equation*}
Hence if, $(f^{p-1}F)^e(x^{-\vv{u}}) \neq 0$, there must exists integers
 $i_1,\ldots,i_n\geq 0$ summing to $p^e-1$ such that  for all $1\leq j\leq n$,  $d_ji_j < p^e u_j$, i.e., $i_j \leq r_j$. In this case, 
\begin{equation}\label{exp-inq: e}
p^e-1 =\sum_{j=1}^n i_j \leq \sum_{j=1}^n r_j  = p^e -\deg(\lpr{p^e\uu}{\vv{d}})
\end{equation}
since $\deg(\vv{u})=1$.
Hence since 
$p^e$, and  each $r_j$, is an integer,  $\deg(\lpr{p^e \uu}{\vv{d}})\in \ZZ$.  
Thus, \eqref{exp-inq: e} forces the degree of  $\lpr{p^e\uu}{\vv{d}}$ to be $0$ or $1$, but since this vector has positive coordinates, its degree must be $1$. 
This means that \eqref{exp-inq: e} is an equality, forcing $i_j = r_j$ for  all $1 \leq j \leq n$.
Since by convention, $\binom{p^e-1}{r_1,\ldots,r_n} = 0$ if $r_1 + \cdots + r_n \neq p^e-1$, the formula holds in general. 

Now, the established formula implies that $(f^{p-1}F)^e(x^{-\uu}) \neq 0$ if and only if  $\binom{p^e-1}{r_1,\ldots,r_n} \not\equiv 0 \bmod p$.  
We take advantage of Lucas' theorem to show that the latter condition holds if and only if $\deg(\lpr{p^t \uu}{\vv{d}}) = 1$ for all $0\leq t \leq e$
\cite{Luc78,Dic02}.

Observe that the telescoping sum $\sum_{i=0}^{e-1} (p - 1)p^i$ equals $p^e-1$, and what's more, is its base $p$ expansion.  Similarly, $\sum_{i=0}^{e-1} a_{ji} p^i$ equals $r_j$ if $a_{ji} = (p\lpr{p^{e-1-i} u_j}{d_j} - \lpr{p^{e-i}u_j}{d_j})/d_j$, noting that $\lpr{u_j}{d_j} = u_j$ since $\deg(\vv{u}) = 1$ implies that $u_j<d_j$ for all $1 \leq j \leq n$.  Moreover, this is a base $p$ expansion for $r_j$ since each $a_{ji}\geq 0$ by virtue of the fact that $\lpr{p \lpr{p^{e-1-i} u_j}{d_j}}{d_j} = \lpr{p^{e-i}u_j}{d_j}$, and because $a_{ji} < p\lpr{p^{e-1-i} u_j}{d_j}/d_j < p d_j/d_j = p$.
Hence, Lucas' theorem tells us that 
\begin{equation} \label{Lucas-diagonal: e}
\binom{p^e-1}{r_1, \ldots, r_n} \equiv \prod_{i=0}^{e-1} \binom{p-1}{a_{1i}, \ldots, a_{ni}}  \bmod p.
\end{equation}

Observe that for any $i$, as long as $\sum_{j=1}^n a_{ji}  = p-1$, $\binom{p-1}{a_{1i}, \ldots, a_{ni}}$ is a positive integer that is not a multiple of $p$.  Hence \eqref{Lucas-diagonal: e} implies that $\binom{p^e-1}{r_1, \ldots, r_n} \not\equiv 0 \bmod p$ if and only if for all $0 \leq i \leq e-1$,
\begin{equation} \label{Lucas-reduction: e}
p - 1 = \sum_{j=1}^n a_{ji}  = p \deg(\lpr{p^{e-1-i}\vv{u}}{\vv{d}}) - \deg(\lpr{p^{e-i}\vv{u}}{\vv{d}}).
\end{equation}
Now, \eqref{Lucas-reduction: e} certainly holds if $\deg(\lpr{p^t \uu}{\vv{d}}) = 1$ for all $0\leq t \leq e$. 
We finish the proof by proving the converse via a straightforward induction on $0 \leq t \leq e$.  The base case is equivalent to our assumption that  $\deg(\vv{u}) = 1$.  Now, assuming that $0 \leq t < e$ and $\deg(\lpr{p^t \vv{u}}{\vv{d}}) = 1$, \eqref{Lucas-reduction: e} with $i = e-1-t$ says that \[p-1 = p\deg(\lpr{p^t \vv{u}}{\vv{d}}) - \deg(\lpr{p^{t+1}\vv{u}}{\vv{d}}) = p - \deg(\lpr{p^{t+1}\vv{u}}{\vv{d}}), \]
so $\deg(\lpr{p^{t+1}\vv{u}}{\vv{d}})=1$ as well, concluding the proof.
\end{proof}

We can now explicitly describe all $f^{p-1}$-skew Frobenius stable elements in $H^n_\fm(R)$.

\begin{theorem}\label{skewstablebasis}
A $\kk$-basis for the $f^{p-1}$-skew Frobenius stable subspace of $H^n_\fm(R)$ is given by the set of all $x^{-\vv{u}}$, where $\vv{u}\in \ZZ_{+}^n$ and each $\lpr{p^e \vv{u}}{\vv{d}}$, $e \geq 1$, has degree $1$. 
In other words, this basis consists of all nonzero $x^{-\vv{u}} \in H^n_\fm(R)$ such that the positive integers $u_1, \ldots, u_n$ satisfy the system of equations 
\begin{equation}\label{list of equations: e}
	\begin{cases}
	1 =&\frac{u_1}{d_1}+\cdots+\frac{u_n}{d_n} \text{,  and} \\
	1 =&\frac{\lpr{u_1p^e}{d_1}}{d_1} +\cdots +\frac{\lpr{u_n p^e}{d_n}}{d_n} \text{ for all } 1 \leq e \leq r-1
	\end{cases}
\end{equation}
where $r$ is the least common multiple, over $1 \leq i \leq n$, of the order of $p$ modulo $d_i$. 
\end{theorem}

\begin{proof}
Recall that $H^n_\fm(R)_{s,f^{p-1}}$ is a vector subspace of $[H^n_\fm(R)]_{-1}$ by Lemma \ref{skewdegf}.
The elements $x^{-\uu}\in H^n_\fm(R)$, where $\uu$ has degree 1, form a $\kk$-basis for $[H^{n}_\fm(R)]_{-1}$.
We first aim to show that every such $x^{-\uu}$ is either $f^{p-1}$-skew Frobenius stable or nilpotent under this action.

If $\uu$ has degree $1$ but does not satisfy  \eqref{list of equations: e}, then for some $t\geq 1$, $\deg(\lpr{p^t \uu}{\vv{d}})\neq 1$.
By Theorem \ref{diagfp-1Faction}, $(f^{p-1}F)^t(x^{-\uu})=0$, and $x^{-\vv{u}}$ is nilpotent under $f^{p-1}F$. Alternatively, if $\uu$ satisfies \eqref{list of equations: e}, then $\deg(\lpr{p^e \uu}{\vv{d}})=1$ for all $e\geq 1$.
Since $\lpr{p\lpr{p^e \uu}{\vv{d}}}{\vv{d}}=\lpr{p^{e+1}\uu}{\vv{d}}$ for all $e \geq 1$, we see that $\lpr{p^e \uu}{\vv{d}} \in \mathbb{Z}^n_+$ also satifies \eqref{list of equations: e}, regardless of $e\geq 1$.
Fix $t\geq 1$ and an integer $w$ such that $wr-t>0$, so that $x^{-\lpr{p^{wr-t}\uu}{\vv{d}}} \in [H^n_\fm(R)]_{-1}$.
Since $p^r \equiv 1\mod d_i$ for each $i$, by Theorem \ref{diagfp-1Faction}, $(f^{p-1}F)^t$ sends $x^{-\lpr{p^{wr-t}\uu}{\vv{d}}}$ to a $\kk^\ast$-multiple of
\[
x^{-\lpr{p^t\lpr{p^{wr-t}}{\vv{d}}}{\vv{d}}}=x^{-\lpr{p^{wr}\uu}{\vv{d}}} = x^{-\lpr{\uu}{\vv{d}}} = x^{-\uu},
\]
where the final equality holds since $\deg(\uu)=1$ implies that $u_i<d_i$ for each $i$.
Hence $x^{-\uu}$ is in the $\kk$-span of the image of $(f^{p-1}F)^t$ for every $t\geq 1$, i.e., $x^{-\uu}\in H^n_{\fm}(R)_{s,f^{p-1}}$.

We have shown thus far that the $f^{p-1}$-skew Frobenius stable subspace contains the $\kk$-span of the elements $x^{-\uu}$ for which $\uu$ satisfies \eqref{list of equations: e}, and that the $f^{p-1}$-skew Frobenius nilpotent stable subspace contains the $\kk$-span of the elements of $x^{-\uu}$ for which $\uu$ fails at least one equation from \eqref{list of equations: e}.
Chambert-Loir proved that a  finite dimensional vector space $V$ equipped with a Frobenius action over a perfect field $\kk$, splits as the direct sum of its stable subspace and its nilpotent subspace $V_{\text{nil}}$ \cite[Lemma 3.3]{MR1654786}.
Since our fixed grading makes $[H^n_\fm(R)]_{-1}$ a finite-dimensional $\kk$-vector space,
\begin{align*}
[H^n_\fm(R)]_{-1} &= \big([H^n_\fm(R)]_{-1}\big)_{s,f^{p-1}} \oplus \big([H^n_\fm(R)]_{-1}\big)_{\text{nil}}\\
&= H^n_\fm(R)_{s,f^{p-1}} \oplus \big([H^n_\fm(R)]_{-1}\big)_{\text{nil}}\\
&\supseteq \kk\big\langle x^{-\uu} \mid \uu \text{ satisfies \eqref{list of equations: e}} \big\rangle \oplus \kk\big\langle x^{-\uu} \mid \deg(\uu)=1 \text{ and }\uu \text{ fails \eqref{list of equations: e}}\big\rangle \\&= [H^n_\fm(R)]_{-1}.
\end{align*}
Therefore, the containment on the third line must be an equality, and  $H^n_\fm(R)_{s,f^{p-1}}$ is the $\kk$-span of all $x^{-\uu}$ such that $\uu$ satisfies \eqref{list of equations: e}.
%
%
%
%
%
\end{proof}

\begin{corollary}\label{diagfstable}
The integer $\sigma_{f^{p-1}}(H^n_\fm(R))  = \sigma(H^{n-1}_\fm(R/(f)))$ is the number of $\vv{u}\in \ZZ_{+}^n$ whose coordinates satisfy the system of equations \eqref{list of equations: e}.
\end{corollary}

\begin{proof} 
The integer $\sigma_{f^{p-1}}(H^n_\fm(R))$, which by Lemma \ref{fp-1F} equals $\sigma(H^{n-1}_\fm(R/(f)))$, is the number of such vectors by Theorem \ref{skewstablebasis}.
\end{proof}

\begin{rmk} \label{FS-diag-dependence}
	Since each equations in the system \eqref{list of equations: e} depends only on the class of $p$ modulo $d_1, \ldots, d_n$, the $F$-stable subspace of $H^{n}_\fm(R/I)$, and hence its dimension, depend only on these equivalence classes by Lemma \ref{fp-1F}, Theorem \ref{skewstablebasis} and Corollary \ref{diagfstable}.
\end{rmk}

In the case that $d_1  = \cdots = d_n$, Corollary \ref{diagfstable} can easily be shown to be equivalent to the description in  
 \cite[Theorem~6.3]{KMSZ} of the Frobenius stable dimension of $H^{n-1}_\fm(R/(f))$ when $f$ is a Fermat hypersurface.  
Note that the proof of \emph{loc.\,cit.\,}performs computations in  $H^{n-1}_\fm(R/(f))$ rather than $H^n_\fm(R)$. 

When $n=2$, our work yields a closed formula for $\sigma(H^1_\fm(R/(f)))$ (consistent with \cite[Theorem 3.5]{DMP24}) the $\dkr$-module length of the first local cohomology module of $R$ with support in $(f)$.  

\begin{theorem}\label{2var}
Suppose that $n=2$, so that $f=x_1^{d_1}+x_2^{d_2}$, and let $d=\gcd(d_1,d_2)$. 
Then the set 
\[
\left\{ x_1^{-{d_1} t/d} x_2^{-{d_2}(d-t)/d} \in H^2_\fm(R) \mid  1 \leq t \leq d-1 \right\}
\]
 is a $\kk$-vector space basis for $H^2_\fm(R)_{s,f^{p-1}}$.  Hence 
$
\sigma(H^1_\fm(R/(f))) = \sigma_{f^{p-1}}(H^2_\fm(R)) = d-1
$, 
and if $\kk$ is algebraically closed, then 
\[
\ell_{\dkr} H^1_{(f)}(R) = 2d-1.
\]
\end{theorem}
\begin{proof}
The second claim is immediate from the first, after noting Lemma \ref{factors} and \cite[Theorem 4.3]{KMSZ}.
Hence by Theorem \ref{diagfstable}, it suffices to show that $({d_1}t/d, {d_2}(d-t)/d)$ is a solution to \eqref{list of equations: e} for all  $1 \leq t \leq e$, and every coordinate pair of positive integers satisfying \eqref{list of equations: e} has this form for some $t$ in this range. 

First consider the first equation, $u_1/d_1 + u_2/d_2 = 1$.  If $u_1 = d_1t/d$ and $u_2 = d_2(d-t)/d$ for any integer $t$, then 
$u_1/d_1 + u_2/d_2 = t/d + (d-t)/d = 1$, so $(u_1, u_2)$ is a solution. 
Notice that a solution to the first equation is equivalent to a solution to the linear Diophantine equation $(d_2/d) u_1 + (d_1/d u_2) = d_1 d_2/d$, and that taking $t=1$ gives the solution $(d_1/d, d_2(d-1)/d)$. 
Hence all solutions to the first equation are those of the form $u_1 = d_1/d + \ell d_1/d = (\ell+1)d_1/d, u_2 = d_2(d-1)/d - \ell d_2/d = d_2(d-\ell-1)/d$ for some $\ell \in \ZZ$, i.e, $u_1 = d_1 t/d, u_2 = d_2(d-t)/d$ for some $t \in \ZZ$.  Moreover, in the latter description, $u_1$ and $u_2$ are both positive exactly if $1 \leq t \leq e$. 

It remains to show that if $1 \leq t \leq d$, then $({d_1}t/d, {d_2}(d-t)/d)$ is a solution to the equation $\lpr{p^e u_1}{d_1}/d_1 + \lpr{p^e u_2}{d_2}/d_2 = 1$ for all $e \geq 1$.  
First notice that for any $\vv{u} \in \ZZ^2_+$ and $e \geq 1$,  $\lpr{p^e u_1}{d_1}/d_1$ and $\lpr{p^e u_2}{d_2}/d_2$ are each strictly between $0$ and $1$ since $p$ is neither a divisor of $d_1$ nor of $d_2$.  Hence it suffices to show that when $\vv{u} = (d_1t/d, {d_2}(d-t)/d)$ for some $1 \leq t \leq d$, then $\lpr{p^e u_1}{d_1}/d_1 + \lpr{p^e u_2}{d_2}/d_2$ is an integer, and thus equals $1$. 

With this choice of $\vv{u}$, since $(p^e u_i - \lpr{p^e u_i}{d_i})/d_i$ is the greatest integer less than $p^e u_i/d_i$ for $i = 1, 2$, their sum is 
\begin{align*}
& \frac{p^e d_1t/d - \lpr{p^e u_1}{d_1}}{d_1} + \frac{p^e {d_2}(d-t)/d - \lpr{p^e u_2}{d_2}}{d_2} \\
= & \ p^e - \left( \frac{\lpr{p^e d_1t/d}{d_1}}{d_1} + \frac{\lpr{p^e {d_2}(d-t)/d}{d_2}}{d_2} \right)   
\end{align*}
so $\lpr{p^e u_1}{d_1}/d_1 + \lpr{p^e u_2}{d_2}/d_2$ is also an integer regardless of the choice of $1 \leq t\leq d$ and $e \geq 1$. 
\end{proof}

\begin{example}
In three or more variables, the number of solutions to the equations in Theorem \ref{diagfstable} can differ depending on the class of $p$ modulo the $d_i$. For example, when $f=x^3+y^3+z^3\in \mathbb{F}_p[x,y,z]$, then $H^3_\fm(R)_{s, f^{p-1}} = \kk\langle (xyz)^{-1} \rangle$ when $p\equiv 1 \bmod 3$, and $H^3_\fm(R)_{s, f^{p-1}} =0$  if $p\equiv 2\bmod 3$.
\end{example}

\begin{rmk}
When $g$ is not a diagonal polynomial, it is possible that no $x^{-\vv{u}}$ is $g^{p-1}$-skew Frobenius stable, but $\sigma_{g^{p-1}}(H^n_\fm(R))\neq 0$.
For example, suppose that $R=\kk[x,y]$, where $\kk$ is any proper perfect extension of $\mathbb{F}_2$.
If $\lambda$ is any nonzero element of $\kk$ for which $\lambda^3\neq 1$, and $g = \lambda^2 x^3+\lambda x^2y+\lambda xy^2+y^3$, then the element $\lambda x^{-2}y^{-1} + x^{-1}y^{-2}\in H^2_\fm(R)$ is $(g^{p-1}F)$-stable but neither standard basis element $x^{-2}y^{-1}$ nor $x^{-1}y^{-2}$ is.
\end{rmk}

\subsection{Connections with $F$-thresholds and base $p$ expansions}

There is an immediate connection between $f^{p-1}$-skew stability and the Frobenius cutoff exponents, which are defined as follows. 

\begin{definition}
Fix ideals $I$ and $J$ of an $F$-finite regular ring $S$ such that  $I\subseteq \sqrt{J}$.
The  \emph{Frobenius cutoff exponent} corresponding to an integer $e \geq 1$ is defined as 
\[
\nu_I^J(p^e) = \max \{ N \mid I^N \not\subseteq J^{[p^e]} \} 
\]
and the  \emph{$F$-threshold of $I$ with respect to $J$} is \[\cft^J(I)=\lim_{e\to\infty} \nu_I^J(p^e)/p^e,\] which exists by \cite[Remark 1.2]{MTW05}.  If $I$ is principal and generated by $g \in S$, then $\nu_g^J(p^e)$ is used to denote  $\nu_I^J(p^e)$, and $\cft^J(g)$ for $\cft^J(I)$.
\end{definition}

\begin{lemma}\label{fthreshold1}
Let $J$ be an ideal of an $F$-finite regular ring $S$ and consider $g\in \sqrt{J}$. Then $\cft^{J}(g)=1$ if and only if $\nu^{J}_g(p^e) = p^e-1$ for all $e\geq 1$.
\end{lemma}
\begin{proof}
Since the limit of $(p^e-1)/{p^e}$ as $p \to \infty$ is $1$, the reverse implication is clear. 

For all $e\geq 1$, $\nu^{J}_g(p^e)/p^e < \cft^{J}(g)$ \cite[Proposition 1.7(5)]{MTW05}.
So, if $\nu^{J}_f(p^e)\geq p^e$ for some $e$, then $\cft^J(g)$ is strictly greater than 1.
On the other hand, if $\nu_g^{J}(p^t)\leq p^t-2$ for some integer $t\geq 1$, then  $g^{p^t-1}\in J^{[p^t]}$, and for all $e\geq 0$,
\begin{equation*}
g^{p^{t+e}-p^e} = (g^{p^t-1})^{p^e} \in (J^{[p^t]})^{[p^e]} = J^{[p^{t+e}]}.
\end{equation*}
Thus, for all $e\geq 1$, $\nu^{J}_f(p^{t+e}) \leq p^{t+e}-p^e-1$, and hence
\begin{equation*}
\cft^{J}(g) =  \frac{\nu^{J}_g(p^{t+e})}{p^{t+e}} \leq \lim_{e\to \infty} \frac{p^{t+e}-1-p^e}{p^{t+e}} = 1-\frac{1}{p^t}<1. \qedhere
\end{equation*}
\end{proof}  

Since in our setting, $f \in R$ is a diagonal polynomial, then $f \in \sqrt{\Delta_\vv{u}} = \fm$ for any $\vv{u}\in \ZZ_{+}^n$.
To simplify notation, we use 
$\nu^{\vv{u}}_f(p^e)$ and $\cft^{\vv{u}}(f)$ to denote $\nu^{\Delta_{\vv{u}}}_f(p^e)$ and $\cft^{\Delta_{\vv{u}}}(f)$, respectively, and refer to $\cft^{\vv{u}}(f)$ as the \emph{$F$-threshold of $f$ with respect to $\vv{u}$}.
 
 Observe that a straightforward induction shows that for any integer $e \geq 1$,  the $e^{\text{th}}$ iterate of the $f^{p-1}$-skew Frobenius map satisfies $(f^{p-1}F)^e=f^{p^e-1}F^e$.
 Then given $\uu\in \ZZ^n_+$, the image of $x^{-\vv{u}}\in H^n_\fm(R)$ under $(f^{p-1}F)^e$ is $f^{p^e-1} x^{-p\uu}$, so that 
 \begin{equation} \label{skew-Frobenius-nonzero-noncontainment}
 	(f^{p-1}F)^e(x^{-\uu}) \neq 0 \iff f^{p^e-1}\not\in \Delta_{\uu}^{[p^e]} = (x_1^{p^eu_1}, \ldots, x_n^{p^eu_n}).
 \end{equation}
 
The following is an alternate characterization of $H^n_\fm(R))_{s, f^{p-1}}$ when $f$ is a diagonal polynomial, in terms of $F$-thresholds.

\begin{prop}\label{altsigma}
The $f^{p-1}$-skew Frobenius stable subspace of  
$H_\fm^n(R)$ has basis \[\left\{x^{-\vv{u}}  \mid \vv{u}\in \ZZ_+^n, \deg(\vv{u}) = 1,\textup{ and }\cft^{\vv{u}}(f) = 1 \right\}.\]
\end{prop}
\begin{proof}
By Theorem \ref{skewstablebasis} and Lemma 
\ref{fthreshold1}, it suffices to show that if $\vv{u} \in \ZZ_+^n$ has degree $1$, $\nu_f^{\vv{u}}(p^e) = p^e-1$ for all $e \geq 1$ if and only if $\deg(\lpr{p^e\vv{u}}{\vv{d}}) = 1$ for all $e \geq 1$.
First observe that if $\nu_f^{\vv{u}}(p^e) = p^e-1$, then 
	by 
	 \eqref{skew-Frobenius-nonzero-noncontainment}, 
	 $(f^{p-1} F)^e(x^{-\vv{u}})\neq 0$, so by Theorem \ref{diagfp-1Faction}, $\deg(\lpr{p^e\vv{u}}{\vv{d}}) = 1$.
	 
On the other hand, if $\deg(\lpr{p^e\vv{u}}{\vv{d}}) = 1$ for all $e \geq 1$, then $(f^{p-1}F)^e(x^{-\vv{u}})\neq 0$ for all $e\geq 1$ by Theorem \ref{diagfp-1Faction}. Hence for each $e\geq 1$, $\nu_f^{\vv{u}}(p^e) \geq p^e-1$ by \eqref{skew-Frobenius-nonzero-noncontainment}.  However, our assumption that $\deg(\vv{u}) = 1$ implies that that $u_i < d_i$ for $1 \leq i \leq n$, so $f^{p^e}\in \Delta^{[p^e]}$, and hence $\nu_f^{\vv{u}}(p^e) < p^e$, so that $\nu_f^{\uu}(p^e) = p^e-1$.
\end{proof}

Given $\uu\in \ZZ_{+}^n$ such that  $u_i\leq d_i$ for each $i$, there is an algorithm for computing $\cft^\uu(f)$
via a natural extension of the one given by Hern\'andez when $\uu=(1,\ldots,1)$ in \cite[Theorem 3.4]{Her15}.

\begin{rmk}\label{truncation}
The \emph{non-terminating base $p$ expansion} of  a real number $\lambda \in (0,1]$  is the unique expression 
 $\lambda =\sum_{e=1}^\infty \lambda_e p^{-e}$ such that 
each $\lambda_e \in \ZZ\cap [0, p-1]$ and the sequence $\{ \lambda_e \}_{e \geq 1}$ is not eventually zero. 
The integer $\lambda_e$ is called the \emph{$e^\text{th}$ digit} of $\lambda$. 

Given $\uu\in \ZZ^n_{+}$ satisfying $u_i\leq d_i$ for each $1 \leq i \leq n$, set $s$ to be the supremum of the set of integers $e$ for which the $e^{\text{th}}$ digits in the non-terminating base $p$ expansions of ${u_1}/{d_1},\ldots,{u_n}/{d_n}$ add without carrying; i.e.,  $\sum_{i=1}^n \left({u_i}/{d_i}\right)_e \leq p-1$, making the convention $s=0$ if this set is empty.
Then
\begin{equation*}
\cft^\uu(f) =
\begin{cases}
\displaystyle\sum_{i=1}^n \frac{u_i}{d_i} &\text{if } s=\infty\\
\frac{1}{p^s} +\displaystyle\sum_{i=1}^n \sum_{e=1}^s \lambda_e p^{-e} &\text{if }s<\infty.
\end{cases}
\end{equation*}
\end{rmk}

%

In Proposition \ref{altsigma}, one cannot remove the hypothesis that $\deg(\vv{u})=1$.
For example, the base $p$ expansion of $1$ is $\sum_{e=1}^\infty (p-1)p^{-e}$, regardless of $p$.  Hence when  $\vv{u} = \vv{d}=(d_1,\ldots,d_n)$ in Remark \ref{truncation}, $s=0$, so $\cft^{\vv{d}}(f)=1$.  However, by Lemma \ref{skewdegf}, $x^{-\vv{d}}$ is not $f^{p-1}$-skew Frobenius stable since $\deg(\vv{d}) = n > 1$.

\subsection{Explicit proper $\dkr$-submodules of $H^1_{(f)}(R)$}\label{exppropersub}
\numberwithin{equation}{subsection}
The first goal of this subsection is to describe an explicit proper $\dkr$-submodule of $H^1_{(f)}(R)$ corresponding to a fixed nonzero $x^{-\vv{u}} \in H^n_\fm(R)_{s, f^{p-1}}$. 
In light of Theorem \ref{skewstablebasis}, we quote freely that $x^{-\vv{u}}\in H^n_\fm(R)_{s,f^{p-1}}$ if and only if $\vv{u} \in \ZZ_+^n$ satisfies
 \eqref{list of equations: e}.
 
\begin{lemma}\label{newcolon}
 If $x^{-\vv{u}}\in H^n_\fm(R)$ is $f^{p-1}$-skew Frobenius stable and $r$ is the least common multiple of the order, over $1\leq i\leq n$, of $p$ modulo $d_i$, then for any $e\geq 1$, $\left(\Delta_{\uu}^{[p^{er}]}:f^{p^{er}-1} \right) = \Delta_{\uu}$.
\end{lemma} 
 
\begin{proof}
 Observe that $g\in \left(\Delta_{\uu}^{[p^{er}]}:f^{p^{er}-1} \right)$ if and only if $g\cdot x^{p^{er}\uu-\lpr{p^{er}\uu}{\vv{d}}} \in \Delta_{\uu}^{[p^{er}]}$ by \eqref{skew-Frobenius-nonzero-noncontainment} and Theorem \ref{diagfp-1Faction}.
 Since $\Delta_{\uu}^{[p^{er}]}$ is generated by the variables to powers, the latter condition holds precisely if each supporting monomial of $g$ multiplies $x^{p^{er}\uu-\lpr{p^{er}\uu}{\vv{d}}}$ into $\Delta_{\uu}^{[p^{er}]}$, which happens if and only if each supporting monomial of $g$ is a multiple of $x_i^{u_i}$ for some $1\leq i \leq n$, which is to say $g\in \Delta_{\uu}$.
 To see this final claim, note that for a vector $\vv{a}\in \NN^n$, the exponent of $x_i$ in the monomial $x^{\vv{a}}x^{p^{er}\uu-\lpr{p^{er}\uu}{\vv{d}}}$ is $a_i +p^{er}u_i - \lpr{p^{er}u_i}{d_i} = a_i-u_i +p^{er}u_i$, since $p^{er}\equiv 1 \bmod d_i$ and $u_i<d_i$.
 Thus, $x^{\vv{a}}x^{p^{er}\uu-\lpr{p^{er}\uu}{\vv{d}}}\in \Delta_{\uu}^{[p^{er}]}$ if and only if for some $1\leq i \leq n$, $a_i-u_i +p^{er}u_i\geq p^{er}u_i$, or $a_i \geq u_i$, so that $x^{\vv{a}}\in \Delta_{\uu}$.
\end{proof}

\begin{rmk}\label{Fefunctor}
	If $I$ is an ideal of $R$ and $F$ denotes the Peskine-Szpiro functor, then $F(R/I) \cong R/I^{[p]}$ \cite[Remark~1.0(d)]{L97},
	so that $F^e(R/I) \cong R/I^{[p^e]}$ for all $e \geq 1$ by induction.   
	Then if $J$ is an ideal containing $I$, by  applying $F^e$ to the short exact sequence 
	$
	0\to J/I \to R/I \to R/J \to 0
	$, one can see that 
	$F^e(J/I) \cong J^{[p^e]}/I^{[p^e]}$. 
\end{rmk}

\begin{lemma}\label{fhom}
Assume that $x^{-\vv{u}}\in H^n_\fm(R)$ is $f^{p-1}$-skew Frobenius stable, and let $r$ be the least common multiple of the order of $p$ modulo $d_i$ over all $1 \leq i \leq n$. 
Then multiplication by $f^{p^r-1}$ defines an injective $R$-module homomorphism $M\to F^r(M)$ for each of $M=\Delta_\uu/(f)$, $R/(f)$, and $R/\Delta_{\uu}$. 
\end{lemma}
\begin{proof}
By Remark \ref{Fefunctor}, we can identify $F^r(\Delta_\uu/(f))$, $F^r(R/(f))$, and $F^r(R/\Delta_\uu)$, with  $\Delta_\uu^{[p^r]}/(f^{p^r})$, $R/(f^{p^r})$, and  $R/\Delta_\uu^{[p^r]}$, respectively.
Multiplication by  $f^{p^r-1}$ is apparently well defined in the first two cases, and constitutes an injective map since $R$ is a domain. 
In the third case, the map is both well defined and injective by Lemma \ref{newcolon}.
\end{proof}

By iteratively applying Remark \ref{Fefunctor} and Lemma \ref{fhom}, we form the following commutative diagram, where the rows are short exact sequences and the columns form directed systems:
\begin{equation}\label{dirsys}
    \begin{tikzcd}[row sep = scriptsize]
        0 \arrow[r] & \dfrac{\Delta_{\vv{u}}}{(f)} \arrow[r] \arrow[d,"f^{p^r-1}"] & \dfrac{R}{(f)} \arrow[r]\arrow[d,"f^{p^r-1}"] & \dfrac{R}{\Delta_{\vv{u}}} \arrow[r]\arrow[d,"f^{p^r-1}"] & 0\\
        0 \arrow[r] & \dfrac{\Delta_{\vv{u}}^{[p^r]}}{(f^{p^r})} \arrow[r] \arrow[d,"f^{p^{2r}-p^r}"] & \dfrac{R}{(f^{p^r})} \arrow[r]\arrow[d,"f^{p^{2r}-p^r}"] & \dfrac{R}{\Delta_{\vv{u}}^{[p^r]}} \arrow[r]\arrow[d,"f^{p^{2r}-p^r}"] & 0\\
        0 \arrow[r] & \dfrac{\Delta_{\vv{u}}^{[p^{2r}]}}{(f^{p^{2r}})} \arrow[r] \arrow[d] & \dfrac{R}{(f^{p^{2r}})} \arrow[r]\arrow[d] & \dfrac{R}{\Delta_{\vv{u}}^{[p^{2r}]}} \arrow[r]\arrow[d] & 0\\
        ~ & \vdots & \vdots & \vdots & ~
    \end{tikzcd}
\end{equation}
Since the vertical maps are injective by Lemma \ref{fhom}, the direct limit along any column is an $F^r$-module \cite[Definition 1.9]{L97}. To describe these limits, we introduce the following notation.

\begin{definition}
Given $\vv{u} \in \ZZ_+^n$, if $r$ is the least common multiple of the orders of $p$ modulo $d_i$ for $1 \leq i \leq n$, we define \[M_{\vv{u}}=\bigcup_{e\in \NN}\Delta_{\vv{u}}^{[p^{er}]}\cdot \frac{1}{f^{p^{er}}} \subseteq R_f.\] 
\end{definition}

\begin{prop}
If $x^{-\vv{u}}\in H^n_\fm(R)$ is $f^{p-1}$-skew Frobenius stable, then $M_\uu$ is an $R$-submodule of $R_f$ containing $R$. Hence, $L_\uu = M_\uu/R$ is an $R$-submodule of $R_f/R = H^1_{(f)}(R)$.
\end{prop} 
\begin{proof}
Each $M_\vv{u}$ is closed under $R$-multiplication since $\Delta_{\vv{u}}^{[p^{er}]}$ is an ideal of $R$.
Towards showing closure under addition, fix , $e'> e$, and $g\in \Delta_{\vv{u}}^{[p^{er}]}$ and $h\in \Delta_{\vv{u}}^{[p^{e'r}]}$. 
Then, since Frobenius powers commute with colons and noting  Lemma \ref{newcolon},
\[
\left (\Delta^{[p^{e'r}]}:f^{p^{e'r}-p^{er}}\right) = \left(\Delta_{\uu}^{[p^{(e'-e)r}]} : f^{p^{(e'-e)r}-1}\right)^{[p^{er}]} = \Delta_{\uu}^{[p^e]}.
\]
In particular, $g\in \left (\Delta^{[p^{e'r}]}:f^{p^{e'r}-p^{er}}\right)$, so that $gf^{p^{e'r}-p^{er}}\in \Delta_{\uu}^{[p^{e'r}]}$, and hence
\[
    \frac{g}{f^{p^{er}}}+\frac{h}{f^{p^{e'r}}} = \frac{gf^{p^{e'r}-p^{er}}+h}{f^{p^{e'r}}} \in \Delta_\uu^{[p^{e'r}]}\cdot\frac{1}{f^{p^{e'r}}}.
\]
To finish up, recall that $\deg(\uu)=1$ implies that $u_i<d_i$ for each $i$.
Hence $f\in \Delta_{\uu}$, so $1=f/f\in M_{\uu}$.

\end{proof}

\begin{lemma}\label{Felim}
    If $x^{-\vv{u}}\in H^n_\fm(R)$ is $f^{p-1}$-skew Frobenius stable, the direct limits along the columns in the diagram \eqref{dirsys} satisfy 
    \begin{align*} &\dlim_e F^{er}\left({\Delta_{\vv{u}}}/{(f)}\right) \cong L_\uu, \\  &\dlim_e F^{er}\left({R}/{(f)}\right) \cong {R_f}/{R}=H^1_{(f)}(R), \text{ and} \\ &\dlim_e F^{er}\left({R}/{\Delta_{\vv{u}}}\right) \cong {R_f}/{M_{\vv{u}}}\cong H^1_{(f)}(R)/{L_\uu}.
    	\end{align*}
\end{lemma}

\begin{proof}
The second of the three limits follows from the identification of $H^1_{(f)}(R)$ with the direct limit of Koszul cohomology modules, and from the fact that the Frobenius powers of an ideal are cofinal with the regular powers.
The first then follows from the second by restricting the map $R/(f^{p^{er}}) \to R_f/R$ given by $g+(f^{p^{er}})\mapsto \frac{g}{f^{p^{er}}}$ to $\Delta_{\uu}^{[p^{er}]}/(f^{p^{er}})$.

Finally, since both  $F^{er}$ and direct limits are exact functors, 
\begin{align*}
\dlim_e ~F^{er}\left( R/ \Delta_\vv{u}\right) &= \dlim_e ~F^{er}\left(\text{coker}\left( \Delta_\vv{u}/(f) \to R/(f)\right) \right)\\
	&\cong\text{coker}
	\left(	\dlim_e~F^{er}\left(\Delta_\vv{u}/(f) \right) \to \dlim_e~F^{er}\left(R /\Delta_\vv{u} \right) \right)\\
	&= \text{coker}\left(M_{\vv{u}}/R \to {R_f}/{R} \right) = {R_f}/M_\vv{u}. \qedhere
\end{align*}
\end{proof}

\begin{rmk}
If $x^{-\vv{u}}\in H^n_\fm(R)$ is $f^{p-1}$-skew Frobenius stable, the following short exact sequence can be viewed in the category of $F^r$-modules or the category of $\dkr$-modules:
 \begin{equation*}
	\begin{tikzcd}
		0 \arrow[r] & L_{\vv{u}} \arrow[r] & H^1_{(f)}(R) \arrow[r] & {H^1_{(f)}(R)}\big/{L_{\vv{u}}} \arrow[r] & 0.
	\end{tikzcd}
\end{equation*}
\end{rmk}

\begin{prop}\label{propersub}
If $x^{-\vv{u}}\in H^n_\fm(R)$ is $f^{p-1}$-skew Frobenius stable, then $L_{\uu}$ is a proper $\dkr$-submodule of $H^1_{(f)}(R)$.
\end{prop}
\begin{proof}
Using the short exact sequence from the previous remark, it suffices to show that the quotient $H^1_{(f)}(R)/L_\uu \cong R_f/M_\uu$ is nonzero.
By Lemma \ref{Felim} and Remark \ref{Fefunctor}, $R_f/M_\uu\cong\dlim_{e} F^{er}(R/\Delta_\uu)\cong \dlim_{e} R/\Delta_\uu^{[p^{er}]}$.
The second limit can also be identified as
    \begin{equation*}
	\dlim_e \left( {R}/{\Delta_\uu^{[p^{er}]}} \right)\cong \left( {\bigsqcup_t R/\Delta_{\vv{u}}^{[p^{er}]}}\right)\bigg/ {\sim}
\end{equation*}
    where $g+\Delta_{\vv{u}}^{[p^{er}]}\sim f^{p^{e'r}-p^{er}}\left(g+ \Delta_{\vv{u}}^{[p^{er}]}\right) = gf^{p^{e'r}-p^{er}}+\Delta_{\vv{u}}^{[p^{e'r}]}$ for all $e'\geq e$. 
    We claim that the equivalence class of $1+\Delta_{\vv{u}}$ is nonzero, in which case $R_f/M_\uu\neq 0$, finishing the proof. 
    
By way of contradiction, assume that it is zero.
Then for some $e\geq 1$, we have $0=f^{p^{er}-1}(1+\Delta_{\vv{u}}) = f^{p^{er}-1}+\Delta_{\vv{u}}^{[p^{er}]}$, which happens if and only if $f^{p^{er}-1}\in \Delta_{\vv{u}}^{[p^{er}]}$. 
However, we know that since $x^{-\uu}$ is $f^{p-1}$-skew Frobenius stable, it is not sent to zero under any iteration of $f^{p-1}F$, i.e., $f^{p^j-1} \not\in \Delta_{\vv{u}}^{[p^j]}$ for all $j\geq 1$, contradicting the existence of $e$.
\end{proof}

\subsection{An explicit $\dkr$-module composition series of $H^1_{(f)}(R)$}

In this subsection, we use the proper $\dkr$-submodules from Proposition \ref{propersub} to write down an explicit composition series of $H^1_{(f)}(R)$.
The length of this composition series is the number of irreducible factors of $f$ plus $\sigma_{f^{p-1}}(H^n_\fm(R))$, by \cite[Theorem 4.3]{KMSZ} and Lemma \ref{fp-1F}.

\begin{notation}
As in Subsection \ref{exppropersub}, we fix the positive integer $r$ which is the least common multiple of the orders of $p$ in $\ZZ/d_i\ZZ$, so that $p^r\equiv 1\bmod d_i$ for each $i$.
Further, we assume that $\{\uu^{(1)},\ldots,\uu^{(t)}\}\subseteq \ZZ_{+}^n$ comprises a complete set of solutions to the equations in Theorem \ref{skewstablebasis}, so that $\{x^{-\vv{u}^{(1)}},\ldots, x^{-\vv{u}^{(t)}}\}$ forms a $\kk$-basis for the $f^{p-1}$-skew Frobenius stable subspace of $H^n_\fm(R)$.
\end{notation}

\begin{lemma}\label{properint}
Fix an integer $2\leq s\leq t$. Then $\bigcap_{i=1}^s \Delta_{\vv{u}^{(i)}} \subsetneq \bigcap_{i=1}^{s-1} \Delta_{\vv{u}^{(i)}}$. As a result, $\bigcap_{i=1}^s L_{\vv{u}^{(i)}} \subsetneq \bigcap_{i=1}^{s-1} L_{\vv{u}^{(i)}}$.
\end{lemma}
\begin{proof}
To see the first claim, note that for some index $1\leq j\leq n$, $u_j^{(s)}$ is strictly greater than $v=\max\{u_j^{(i)}~|~1\leq i <s\}$.
This follows since the $\vv{u}^{(i)}$ are distinct vectors, all necessarily having degree $1$.
In particular, then, $x_j^v\in \Delta_{\uu^{(i)}}$ for each $1\leq i <s$, but $x_j^v \not\in \Delta_{\uu^{(s)}}$.

Further, since $f\in \Delta_{\vv{u}^{(i)}}$ for each $1\leq i \leq t$, this implies that $\frac{x_j^v}{f}\in \bigcap_{i=1}^{s-1} L_{\vv{u}^{(i)}}$.
Suppose towards a contradiction that the equivalence class of $\frac{x_j^v}{f}$ is also in $L_{\uu^{(s)}}$.
By definition, there exists an $e\geq 0$ and $g\in \Delta_{\uu^{(s)}}^{[p^{er}]}$ such that $x_j^v/f - g/f^{p^{er}}\in R$.
This happens if and only if there exists $h\in R$ for which $g=f^{p^{er}-1}(hf-x_j^v)$.
Since $g\in \Delta_{\uu^{(s)}}^{[p^{er}]}$, this shows that $hf-x_j^v \in\left(\Delta_{\uu^{(s)}}^{[p^{er}]}:f^{p^{er}-1}\right)$, and this colon ideal is $\Delta_{\uu^{(s)}}$ by Lemma \ref{newcolon}.
Since $f\in \Delta_{\uu^{(s)}}$, this implies $x_j^v\in \Delta_{\uu^{(s)}}$, contradicting the fact that $v < u_j^{(s)}$ by construction.
%
%
\end{proof}

We are now ready to write down explicit composition series for $H^1_{(f)}(R)$.
In light of Lemma \ref{factors} and Theorem \ref{2var}, we handle the cases $n=2$ and $n\geq 3$ separately.

\begin{theorem}\label{2var-filt}
Suppose $\kk$ is algebraically closed, $n=2$, and let $d=\gcd(d_1,d_2)$.
Let $\omega_i$, where $1\leq i \leq d$ are the distinct $d^{\text{th}}$ roots of $-1$ in $\kk$.
For $1\leq j \leq d$, let $q_j = (x_1^{d_1/d}-\omega_i x_2^{d_2/d})$, so that $f=q_1\cdots q_d$ by Lemma \ref{factors}.
If $W_j=\bigcap_{i=1}^j L_{\uu^{(i)}}$, then a $\dkr$-module composition series of $H^1_{(f)}(R)$ is given by
\begin{align*}
        0 \subsetneq& H^1_{(q_1)}(R) \cap W_{d-1} \subsetneq H^1_{(q_1q_2)}(R) \cap W_{d-1} \subsetneq \cdots \subsetneq H^1_{(q_1\cdots q_{d-1})}(R) \cap W_{d-1}\subsetneq \\
        &  W_{d-1} \subsetneq W_{d-2} \subsetneq \cdots \subsetneq W_1 \subsetneq H^1_{(f)}(R).
\end{align*}
\end{theorem}
\begin{proof}
Note first that for each $1\leq j \leq d$, the product $q_1\cdots q_j$ divides $f$, so that $R_{q_1\cdots q_j}$ is naturally identified as an $\dkr$-submodule of $R_f$, and hence $H^1_{(q_1\cdots q_j)}(R)$ is naturally identified as an $\dkr$-submodule of $H^1_{(f)}(R)$.

To see that each containment in the first row is proper, fix a monomial $g\in \bigcap_{i=1}^{d-1} \Delta_{\vv{u}^{(i)}}$. 
Then for each $1\leq j \leq d$, 
\begin{equation*}
\frac{gq_{j+1} \cdots q_d}{f} = \frac{g}{q_1\cdots q_j} \in H^1_{(q_1\cdots q_j)}(R) \bigcap \left(\bigcap_{i=1}^{d-1} \Delta_{\vv{u}^{(i)}}\cdot \frac{1}{f}\right) \backslash H^1_{(q_1\cdots q_{j-1})}(R)
\end{equation*}
since $q_j$ does not divide $g$. The final containment is proper by Proposition \ref{propersub}, and each other containment in the second row is proper by Lemma \ref{properint}.

To see that this is a saturated chain of $\dkr$-modules, note that it has the maximum possible length as bounded by \cite[Theorem 4.3]{KMSZ}, using Lemma \ref{factors} and Corollary \ref{diagfstable}.
\end{proof}

\begin{theorem}\label{nvar-filt}
    Suppose $n\geq 3$. Then
    \begin{equation*}
        0 \subsetneq \bigcap_{i=1}^t L_{\uu^{(i)}} \subsetneq \bigcap_{i=1}^{t-1}L_{\uu^{(i)}} \subsetneq \cdots \subsetneq L_{\uu^{(1)}} \subsetneq H^1_{(f)}(R).
    \end{equation*}
    is a composition series for $H^1_{(f)}(R)$.
\end{theorem}
\begin{proof}
The final containment being proper is Proposition \ref{propersub}, and the remaining are proper by Lemma \ref{properint}.

To see that this is a saturated chain of $\dkr$-modules, note that it has the maximum possible length as bounded by \cite[Theorem 4.3]{KMSZ}, using Lemma \ref{factors} and Corollary \ref{diagfstable}.
\end{proof}

\begin{rmk}
Recall that $R$ itself is a simple $\dkr$-module.
As such, one can obtain a $\dkr$-module composition series for $R_f$ by replacing every $L_{\uu^{(i)}}$ and $H^1_{(q_1\cdots q_j)}(R)$ in Theorems \ref{2var-filt} and \ref{nvar-filt} by $M_{\uu^{(i)}}$ by $R_{q_1\cdots q_j}$, respectively, and by starting the ascending chains at $R$ instead of 0.
\end{rmk}

\begin{rmk}\label{coefficientsnot1}
If $f=\sum_{i=1}^n x_i^{d_i}$ and $g=\sum_{i=1}^n \alpha_i x_i^{d_i}$, where each $\alpha_i\in \kk^\times$, then $f$ and $g$ are projectively equivalent via the change of coordinates map sending $x_i \mapsto \alpha_i x_i$. 
The number of irreducible factors of $f$ is equal to the number of irreducible factors of $g$.
Note that the proof of Theorem \ref{diagfstable} shows that the $f^{p-1}$-skew Frobenius stable elements of $H^n_\fm(R)$ depend only on the exponents appearing in $f$, not the coefficients.
Moving beyond Remark \ref{projequiv}, this proves that $g^{p-1}$-skew Frobenius stable subspace of $H^n_\fm(R)$ is the same set as the $f^{p-1}$-skew Frobenius stable subspace.
Thus, Theorem \ref{skewstablebasis}, Corollary \ref{diagfstable}, and Theorems \ref{2var-filt} and \ref{nvar-filt} are all true as stated when we replace $f$ with $g$.
\end{rmk}

\section{Frobenius Forms}\label{frobformsec}

In this section, we characterize the $f^{p-1}$-skew Frobenius stable dimension of the top local cohomology module of $\widehat{R_P}$, where $f$ is a Frobenius form and $P$ is any prime in the singular locus of $f$.
Specifically, we show that for almost all Frobenius forms $f$, every $P\in \sing(f)$ has $\sigma_{f^{p-1}}(H^{\dim(\widehat{R_P})}_{P\widehat{R_P}}(\widehat{R_P})) =0$.

A \emph{Frobenius form} in $R=\kk[x_1,\ldots,x_n]$ is a degree $q+1$ form in $\fm^{[q]}$, where $q$ is a positive power of $p$.
Frobenius forms are the ``most singular'' with respect to the $F$-pure threshold, in the following sense: a reduced homogeneous polynomial $f$ with degree at least 2 has $F$-pure threshold at least $\frac{1}{\deg(f)-1}$, and this is an equality if and only if $f$ is a Frobenius form \cite[Theorems 3.1 and 4.3]{KKPetc}

Throughout this section, $q$ is a positive power of $p$.
Remarkably, there is a bijection between the projective equivalence classes of nondegenerate (cannot be written as a polynomial in fewer than $n$ variables under a linear change of coordinates) Frobenius forms of degree $q+1$ and the partitions of $n$ \cite[Theorem 7.1]{KKPetc}.
Given a partition $r_1+\cdots+r_t$ of $n$, define the \emph{representing matrix} $J$ to be the $n\times n$ block diagonal matrix with blocks $J_{r_i}$, where $J_s$ is defined as $[1]$ if $s=1$, and the $s\times s$ matrix with 1 as the super-diagonal entries and 0 elsewhere if $s\geq 2$.
The Frobenius form \emph{in standard form} of degree $q+1$ corresponding to the given partition is $f=\begin{bmatrix}x_1^q & \cdots & x_n^q\end{bmatrix} J \begin{bmatrix}x_1 & \cdots & x_n\end{bmatrix}^T$.

\begin{example}\label{diagfrobform}
Consider the partition $n=1+\cdots+1$ and assume that $n\geq 3$. 
The Frobenius form of degree $q+1$ in standard form is the diagonal polynomial $f=x_1^{q+1}+\cdots +x_n^{q+1}$.
There are no solutions $\uu\in \ZZ_{+}^n$ to the equations 
\[u_1+\cdots+u_n = q+1~\text{ and }~\lpr{u_1q}{(q+1)}+\cdots + \lpr{u_nq}{(q+1)} = q+1.\]
Indeed, the first equation implies that each $u_i$ is strictly less than $q+1$, so $\lpr{u_iq}{(q+1)} =\lpr{-u_i}{(q+1)} = q+1-u_i$.
Substituting this into the second equation yields $(n-1)(q+1)=q+1$, contradicting the fact that $n\geq 3$.
By Theorem \ref{diagfstable}, then, there are no $(f^{p-1}F)$-stable elements in $H^n_\fm(R)$.
Since this diagonal polynomial defines an isolated singularity at the origin and since $f$ is irreducible by Lemma \ref{factors}, $H^1_{(f)}(R)$ is a simple $\dkr$-module by \cite[Theorem 4.3]{KMSZ}.
\end{example}

For nondiagonal Frobenius forms, we must also study the skew Frobenius stable dimensions of the top local cohomology modules when we localize at other singular primes of $f$, since we know that the non-$F$-rational locus $A = R/(f)$ is a subset of of the singular locus.
When the Frobenius form is in standard form, we can compactly describe the singular locus.
To do so, we fix the following notation for the following lemma and for Subsection \ref{FFstab}.

\begin{notation}\label{FFnotation}
Fix $q$ a positive integer power of $p$, and a partition $\lambda$ of $n$ with parts $ r_1 \geq r_2 \geq \cdots \geq r_t \geq 1$.  Let $f$ be the Frobenius form in standard form corresponding to $\lambda$ of degree $q$, i.e.,  
\[f = \sum_{i=1}^t \begin{bmatrix} x_{i1}^q & x_{i2}^q & \cdots & x_{i, r_i}^q \end{bmatrix} J_{r_i} \begin{bmatrix} x_{i1} \\  x_{i2} \\ \vdots \\ x_{i, r_{i}} \end{bmatrix}. \] 
\end{notation}

\begin{lemma}\label{frobsing}
Following Notation \ref{FFnotation}, the singular locus of $f$ is given by 
\[ \sing(f)=\mathbb{V}(x_{ij}~|~j<r_i,\text{, or }j=r_i=1).\]
Thus, the dimension of the singular locus is $n-\rank(J)$, the number of rows in the representing matrix $J$ which are entirely zero.
\end{lemma}
\begin{proof}
Since the entries of $J$ are either 0 or 1, the singular set can be computed as the kernel of $J^T$ by \cite[Proposition 5.4]{KKPetc}.
Moreover, since $J^T$ is block diagonal, we can instead compute the kernel of each block, then take the intersection of the corresponding kernels.
If $r_i=1$, $J_{r_i}^T$ is the matrix whose only entry is $1$, which has trivial kernel.
For $r_i\geq 2$, $J_{r_i}^T$ sends the vector $\begin{bmatrix} x_{i1} & \cdots & x_{i,r_i} \end{bmatrix}^T$ to $\begin{bmatrix}0 & x_{i1} & \cdots & x_{i,r_i-1} \end{bmatrix}^T$.
For the vector $\begin{bmatrix} x_{i1} & \cdots & x_{i,r_i} \end{bmatrix}^T$ to be in the kernel of $J_{r_i}^T$, then, it is necessary that $x_{i1},\ldots,x_{i,r_i-1}$ are all zero.
By ranging over all the blocks, the claim follows.
\end{proof}

\subsection{Frobenius stability of Frobenius forms}\label{FFstab}

Consider first the case that $n=2$, so that the only Frobenius forms, up to projective equivalence, are $f=x_1^{q+1}+x_2^{q+1}$ and $g=x_1^qx_2$.
Note that $f$ is a diagonal polynomial defining an isolated singularity at the origin, so that $\sigma(H^1_{\fm}(R/(f)))=q$ by Theorem \ref{2var}.
Moreover, $g$ is a nondegenerate monomial, so $\sigma(H^1_{\fm}(R/(g)))=1$ by Remark \ref{monomialexample}.
Finally, the only other prime in the singular locus of $g$ is $(x)$, and methods similar to Remark \ref{monomialexample} show that $\sigma(H^0_{(x)}(\widehat{R/(g)}_{(x)}) = 1$ as well.

We now shift our focus to the case that $n\geq 3$.
Following Notation \ref{FFnotation}, fix minimal generators for $P \in \sing(f)$ that include all indeterminates in $P$, writing $P = (x_{ij} \mid x_{ij} \in P) + (g_1, \ldots, g_s)$ for some $s \geq 0$, where we take each $g_i \in \kk[x_{ij} \mid x_{ij} \notin P ] \subseteq R$.  
By the Cohen structure theorem, \[\widehat{R}_P \cong \mathbb{F}\psl x_{ij} , y_{\ell }\mid x_{ij} \in P, 1 \leq \ell \leq s\psr, \text{ where } \mathbb{F} \cong R_P/P R_P.\]  Observe that with this identification, under the natural inclusion $R_P \hookrightarrow \widehat{R}_P$, $x_{ij} \mapsto x_{ij}$ if $x_{ij} \in P$, $g_\ell \mapsto y_\ell$ for $1 \leq \ell \leq s$, and if $x_{ij} \notin P$, then it maps to a nonzero element of $\mathbb{F}$.  
Hence the image of $f$ in $R_P$ can be naturally identified as an element of the polynomial subring $\mathbb{F}[x_{ij} \mid x_{ij} \in P]$ of $\mathbb{F}\psl x_{ij}, y_{\ell} \mid x_{ij} \in P, 1 \leq \ell \leq s\psr$.

Fix the following grading on the polynomial subring $\mathbb{F}[x_{ij}, y_\ell \mid x_{ij} \in P, 1 \leq \ell \leq s]$ of $\mathbb{F}\psl x_{ij}, y_{\ell} \mid x_{ij} \in P, 1 \leq \ell \leq s\psr$:  $\deg(y_\ell) = 0$ for all $1 \leq \ell \leq s$, and 
\begin{align*}
	\deg(x_{ij}) = \frac{1}{q+1} \cdot 
	\begin{cases}
	1 & r_i = 1 \\
	1 + (-1)^{r_i - j}q^{-r_i+j-1}	& x_{i, r_i} \in P \text{ and } r_i > 1 \\
	1 + (-1)^{r_i - j + 1}q^{-r_i+j} & x_{i, r_i} \notin P
	\end{cases}.
\end{align*}

Under this grading, $f$ is homogeneous of degree $1$:
By Lemma \ref{frobsing}, $\sing(f) = \mathbb{V}(x_{ij} \mid j < r_i, \text{ or } j = r_i = 1)$, so $P$ contains all $x_{ij}$ except possibly the $x_{i, r_i}$ for which  $r_i>1$.
Fix $1 \leq i \leq t$.  If $r_i=1$, then  $\begin{bmatrix} x_{i1}^q \end{bmatrix} J_{r_i} \begin{bmatrix} x_{i1}  \end{bmatrix} = x_{i1}^{q+1}$ has degree $(q+1) \cdot 1/(q+1) = 1$. Otherwise, 
\[
\begin{bmatrix}x_{i1}^q & \cdots & x_{i, r_i}^q \end{bmatrix} J_{r_i} \begin{bmatrix} x_{i1} \\ \vdots \\ x_{i, r_i} \end{bmatrix} = x_{i 1}^q x_{i 2} + \cdots + x_{i, r_i-2}^q x_{i, r_i-1} + \begin{cases} x_{i, r_i-1}^q x_{i, r_i} & \text{if } x_{i, r_i} \in P \\  
	c x_{i, r_i-1}^q &\text{if } x_{i, r_i} \notin P
	\end{cases}
\]
where $c \in \mathbb{F}^\times$ is the image of $x_{i, r_i}$ in $\mathbb{F} = R_P/P R_P$.
If $x_{i,r_i}\in P$, then for $1 \leq j \leq r_i-1$, 
\[
(q+1) \deg(x_{ij}^q x_{i, j+1}) = q (1+ (-1)^{r_i-j}q^{-r_i+j-1})   + 1 + (-1)^{r_i-j-1}q^{-r_i +j} = q+1.
\]
On the other hand, if $x_{i,r_i}\notin P$ and $1 \leq j \leq r_i-2$, then 
\[
(q+1) \deg(x_{ij}^q x_{i, j+1}) = q (1+ (-1)^{r_i-j+1}q^{-r_i+j})   + 1 + (-1)^{r_i-j}q^{-r_i +j+1} = q+1
\]
and $\deg(c x_{i, r_i-1}^q)  = 1/(q+1) \cdot (1 + (-1)^0 q) = 1$. 

\begin{lemma} \label{q-divisible: L}
Suppose that $r_1>1$. Then the integer $q^{r_1}(q+1)\deg(x_{ij})$ is divisible by $q$ unless $r_i = r_1$, $x_{i, r_1} \in P$, and $j=1$.
Moreover, this integer is divisible by $q^2$ unless $r_i = r_1$ and $j=1$, or $x_{i, r_i} \in P$ and either $r_i=r_1$ and $j=2$, or $r_i=r_1-1$ and $j=1$. 
\end{lemma}

\begin{proof}
If $r_i=1$, then $q^{r_1}(q+1)\deg(x_{ij}) = q^{r_1}$, and $r_1 \geq 2$ by assumption, so the integer is always divisible by $q^2$.

Suppose next that $x_{i, r_i} \in P$, where $r_i>1$. Then 
\[
q^{r_1}(q+1) \deg(x_{ij}) = q^{r_1} + (-1)^{r_i-j}q^{r_1-r_i+j-1}
\]  
and $r_1-r_i+j-1 \geq 1$ unless both of the nonnegative integers $r_1-r_i$ and $j-1$ are $0$, i.e., $r_i=r_1$ and $j = 1$.  Moreover, $r_1-r_i+j-1 \geq 2$ unless both $r_1-r_i$ and $j$ are $0$, or one equals $1$ and the other $0$, i.e., $r_i=r_1$ and $1 \leq j \leq 2$, or $r_i=r_1-2$ and $j=1$.

Finally, assume that $x_{i, r_i} \notin P$.  Then 
\[
q^{r_1}(q+1) \deg(x_{ij}) = q^{r_1} + (-1)^{r_i-j+1}q^{r_1-r_i+j}
\]
and $r_1-r_i+j \geq j \geq 1$, and is at least $2$ if and only if $r_i<r_1$ or $j \geq 2$. 
\end{proof}

\begin{lemma} \label{sum-degree-bound: L}
Fix $1 \leq i \leq t$.
\begin{enumerate}
\item[\textup{(1)}] If $x_{i, r_i} \in P$ and $1 \leq \ell \leq r_i$, then $(q+1)\sum_{j=\ell}^{r_i} \deg(x_{ij}) \geq r_i - \ell + 1$.
\item[\textup{(2)}] If $x_{i, r_i } \notin P$ and $1 \leq \ell \leq r_i-1$, then $(q+1)\sum_{j=\ell}^{r_i-1} \deg(x_{ij}) \geq r_i - \ell$
\end{enumerate}	
\end{lemma}

\begin{proof}
First assume that $x_{i, r_i} \in P$.  If $r_i = 1$, then $(q+1)\deg(x_{i1})= 1$, and the statement holds.  If $r_i>1$ and $1 \leq \ell \leq r_i$, then 
\begin{align*}
	(q+1)\sum_{j=\ell}^{r_i} \deg(x_{ij}) &= \sum_{j=\ell}^{r_i} 1 + \sum_{j=\ell}^{r_i} (-1)^{r_i-j}q^{-r_i+j-1} \\
	&= (r_i - \ell + 1) + q^{-1}(1 - q^{-1} + q^{-2} + \cdots + (-1)^{r_i-\ell} q^{-r_i+\ell} )
\end{align*}
which is at least $r_i-\ell+1$.  
Similarly, if $x_{i, r_i} \notin P$ and $1 \leq \ell \leq r_i-1$, then 
\begin{align*}
	(q+1)\sum_{j=\ell}^{r_i-1} \deg(x_{ij}) &= \sum_{j=\ell}^{r_i-1} 1 + \sum_{j=\ell}^{r_i-1} (-1)^{r_i-j+1}q^{-r_i+j} \\
	&= (r_i - \ell) + q^{-1}(1 - q^{-1} + q^{-2} + \cdots + (-1)^{r_i-\ell} q^{-r_i+\ell} )
\end{align*}
which  is at least $r_i-\ell$.
\end{proof}

\begin{theorem}\label{frobformgeq4}
Suppose that $f$ is a nondegenerate Frobenius form of degree $q+1$ in $n \geq 3$ variables over a field.  
Then  for any $P\in \sing(f)$, \[\sigma_{f^{p-1}}(H^{n-\dim(R/P)}_{P\widehat{R_P}}(\widehat{R_P})) =0\]
unless $f$ is projectively equivalent to $x_{1}^qx_{2} + x_{2}^qx_{3}$,  and $x_3 \notin P$.
\end{theorem}

\begin{proof} 
By Example \ref{diagfrobform}, we can assume that $f$ is not a diagonal polynomial, i.e., $\lambda$ has a part of size greater than $1$, or equivalently, $r_1 \geq 2$.

By way of contradiction, assume that  $(H^{n-\dim(R/P)}_{P\widehat{R_P}}(\widehat{R_P}))_{s,f^{p-1}} \neq 0$ for some $P \in \sing(f)$.  Since $\deg(y_\ell) = 0$ for all $1 \leq \ell \leq s$, Lemma \ref{skewdegf} ensures that, for each $x_{ij} \in P$, there exists a  positive integer $u_{ij}$, such that the sum of $\deg(x_{ij}) u_{ij}$ over all $x_{ij} \in P$ equals $1$.

Let $\mathcal{A}$ be the set of integers $1 \leq i \leq t$ for which  $x_{i, r_i} \in P$, and $\mathcal{B}$ the set for which $r_i =r_1$.  
 For $i \in \mathcal{A} \cap \mathcal{B}$, 
 $(q+1)\deg(x_{i 1}) = 1 + (-1)^{r_1-1} q^{-r_1}$, and by Lemma \ref{q-divisible: L}, 
\[
0 \equiv q^{r_1}(q+1) \equiv \sum_{x_{ij} \in P} q^{r_1}(q+1)\deg(x_{ij}) u_{ij} \equiv (q^{r_1} + (-1)^{r_1-1}) \sum_{i \in \mathcal{A} \cap \mathcal{B}} u_{i1} \bmod q.
\]
Since $p \nmid (q^{r_1} + (-1)^{r_1-1})$, $\sum_{i \in \mathcal{A} \cap \mathcal{B}} u_{i1} = q \ell$ for some integer $\ell \geq 0$.  
Hence 
\begin{equation}\label{degree-equation: e}
\begin{aligned}
q+1 &= (1 + (-1)^{r_1-1}q^{-r_1})q \ell + \sum_{\substack{i \in \mathcal{A} \cap \mathcal{B} \\ 2 \leq j \leq r_1 }}(q+1)\deg(x_{ij}) u_{ij} \\ & \hspace{1cm} + \sum_{\substack{i \in \mathcal{A} \setminus \mathcal{B} \\ 1 \leq j \leq r_i}} (q+1)\deg(x_{ij}) u_{ij}  + \sum_{\substack{i \notin \mathcal{A} \\ 1 \leq j \leq r_i-1}} (q+1)\deg(x_{ij}) u_{ij}.
\end{aligned}
\end{equation}

First assume that $\mathcal{A} \cap \mathcal{B} \neq \varnothing$, so $\ell \geq 1$. 
As each $u_{ij} \geq 1$ as well, 
\begin{align*}
q+1 \geq q + (-1)^{r_1-1}q^{-r_1+1} + \sum_{i \in \mathcal{A} \cap \mathcal{B}} (r_1-1) + \sum_{i \in \mathcal{A} \setminus \mathcal{B}} r_i + \sum_{i \notin \mathcal{A}} (r_i -1) 
\end{align*}
by Lemma \ref{sum-degree-bound: L}.
Hence
\begin{align*}
(r_1-1)b_{r_1} + \sum_{1 \leq j < r_1} j b_{j}  + \sum_{2 \leq j \leq r_1} (j-1)c_j  \leq 1 + (-1 )^{r_1}q^{-r_1+1}
\end{align*}
where $b_j$ is the number of $1 \leq i \leq t$ such that $r_i = j$---the number of parts of $\lambda$ of size $j$---for which $x_{i, r_i} \in P$, and $c_j$ is the number for which $r_i = j$ and $x_{i, r_i} \notin P$.
Since $1 + (-1 )^{r_1}q^{-r_1+1} \leq 1 + q^{-r_1+1} < 2$ and the left-most quantity is an integer, it is at most $1$. 
Moreover, each summand is a nonnegative integer.

By assumption, $b_{r_1} \geq 1$ and $r_1 \geq 2$, so $(r_1-1)b_{r_1} \geq 1$, forcing $b_{r_1}=1, r_1=2$, and all other summands to equal $0$.  Hence  $c_2 \leq (r_2-1)c_2 = 0$, so $c_2 =0$, and $b_1=0$, so $\lambda$ has exactly one part, $r_1=2$.  Hence $n = r_1 = 2$, but as we assumed that $n \geq 3$, we conclude that  $\mathcal{A} \cap \mathcal{B} = \varnothing$.

Assuming now that $\mathcal{A} \cap \mathcal{B} = \varnothing$, $\ell = 0$ in \eqref{degree-equation: e}.  Let $\mathcal{C} \subseteq \mathcal{A}$ denote the set of integers $1 \leq i \leq t$ for which $x_{i, r_i} \in P$ and $r_i = r_1-1 > 1$.
Then by Lemma \ref{q-divisible: L},  
\[
0 \equiv q^{r_1}(q+1) \equiv \ (q^{r_1}+(-1)^{r_1} q)\cdot \sum_{i \in (\mathcal{B}\setminus\mathcal{A}) \cup \mathcal{C}} u_{i1}  \bmod q^2
\]
since $r_1 \geq 2$ and $(q+1)\deg(x_{i1}) = 1+(-1)^{r_1} q^{-r_1+1}$ if $i \in \mathcal{B} \setminus \mathcal{A}$ or $i \in \mathcal{C}$.
 As $q^{r_1}+(-1)^{r_1} q = q(q^{r_1-1}+(-1)^{r_1})$ and $p \nmid (q^{r_1-1}+(-1)^{r_1})$, $\sum_{i \in (\mathcal{B} \setminus \mathcal{A}) \cup \mathcal{C}} u_{i1} = q \ell'$ for some integer $\ell'\geq 0$. Thus, \eqref{degree-equation: e} has the form 
\begin{equation}\label{degree-equation-2: e}
	\begin{aligned}
q+1 &= (1+(-1)^{r_1}q^{-r_1+1})q\ell' +  \sum_{\substack{i \in (\mathcal{B} \setminus \mathcal{A}) \cup \mathcal{C} \\ 2 \leq j \leq r_1 -1}}(q+1)\deg(x_{ij}) u_{ij}	\\ & \hspace{1cm} + \sum_{\substack{i \in \mathcal{A}\setminus \mathcal{C} \\ 1 \leq j \leq r_i}} (q+1)\deg(x_{ij}) u_{ij} + \sum_{\substack{i \notin \mathcal{A} \cup \mathcal{B}\\ 1 \leq j \leq r_i-1}} (q+1)\deg(x_{ij}) u_{ij}.
\end{aligned}
\end{equation}
Now, $\ell'$ is positive since $1 \in \mathcal{B}\setminus\mathcal{A}$ by our assumption that $\mathcal{A} \cap \mathcal{B} = \varnothing$, and  each $u_{i1} \geq 1$. 
Calling on Lemma \ref{sum-degree-bound: L}, we have that 
\[
q+1 \geq q + (-1)^{r_1}q^{-r_1+2} + \sum_{i \in \mathcal{B} \setminus \mathcal{A}}(r_1-2) + \sum_{i \in \mathcal{C}}(r_1-1) + \sum_{i \in \mathcal{A} \setminus \mathcal{C}} r_i + \sum_{i \notin \mathcal{A} \cup \mathcal{B}} (r_i-1)
\]
so 
\begin{equation}
\label{sum-empty: e}
(r_1-2)c_{r_1} + (r_1-1)b_{r_1-1} + \sum_{1 \leq j \leq r_1-2} j b_j + \sum_{2 \leq j \leq r_1-1} (j-1)c_j  
\leq 1 + (-1)^{r_1-1}q^{-r_1+2}.
\end{equation}
First suppose that $r_1 \geq 3$.  Then $1 + (-1)^{r_1-1}q^{-r_1+2}< 2$, and since the left-hand side of \eqref{sum-empty: e} is a nonnegative integer, it must equal $1$ or $0$.  Since $\mathcal{A} \cap \mathcal{B} = \varnothing$, $b_{r_1}=0$ and $c_{r_1} > 0$, so $(r_1-2)c_{r_1} \geq 1$, and equality is achieved if and only if $r_1=3$ and $c_{3}=1$.  Hence $b_3=0$, and as each summand in \eqref{sum-empty: e} is nonnegative, $c_2  = b_2 =b_1 = 0$.
Therefore, $\lambda$ consists only of one part of size $3$ and $f = x_{11}^q x_{12} + x_{12}^q x_{13}$, marking the exception in the statement. 

On the other hand, if $r_1 = 2$, then  $1 + (-1)^{r_1-1}q^{-r_1+2} = 0$.  Hence, each summand in \eqref{sum-empty: e} must equal $0$, so in particular, $b_1 = 0$. Moreover, since $\mathcal{A} \cap \mathcal{B} = \varnothing$, $b_{2} = 0$.  Therefore, $n$ is even, $t = n/2 = c_2$, and $r_i = 2$ for all $i$.  Hence $f = \sum_{i=1}^{n/2} c_i x_{i1}^q$ for some $c_i \in \mathbb{F}^\times$, and 
$\deg (x_{i1}) = 1/(q+1) \cdot (1 + 1/q) = 1/(q+1) \cdot (q+1)/q = 1/ q$.

Let $\mathfrak{n}$ be the maximal ideal of $T = (R_P/P R_P)\psl x_{ij} , y_{\ell }\mid x_{ij} \in P, 1 \leq \ell \leq s\psr $.
There exist positive integers $u_{i1}$ for $1 \leq i \leq n/2$, and $w_\ell$ for $1 \leq \ell \leq s$, such that $\sum_{i=1}^{n/2} (1/q) \cdot u_{i1} = 1$ and the element $z = (\prod_{i=1}^{n/2} x_{i1}^{-u_{i1}} ) \cdot (\prod_{\ell=1}^s y_\ell^{-w_\ell} )$ of $H^{n/2+s}_{\mathfrak{n}}(T)$ satisfies $(f^{p-1}F)^e (z) \neq 0$, where $e$ is such that $q = p^e$. Indeed, by Lemma \ref{fp-1F}, if $(f^{p-1}F)^e (z) = 0$ for all such $z$, then $(H^{n/2+s}_{\mathfrak{n}}(T))_{s,f^{p-1}} = 0$, a contradiction.

Now, $(f^{p-1}F)^e (z) = f^{q-1}F^e(z) = f^{q-1} \cdot (\prod_{i=1}^{n/2} x_{i1}^{-qu_{i1}} ) \cdot (\prod_{\ell=1}^s y_\ell^{-q w_\ell} )$. Via the multinomial expansion of $f^{p-1}$, since this element is nonzero, there exist nonnegative integers $j_{i1}$, $1 \leq i \leq n/2$, and $j'_\ell$, $1 \leq \ell \leq s$,  such that 
$\sum_{i=1}^{n/2}j_{i1} + \sum_{\ell=1}^s j'_s = q-1$ 
and for which  $q j_{i1} < q u_{i1}$ for $1 \leq i \leq n/2$, and $q j'_\ell < q w_\ell$ for $1 \leq \ell \leq s$.  In particular, 
$j_{i1} \leq u_{i1}-1$ for all $1 \leq i \leq n/2$, and 
\[
q - 1 \leq \sum_{i=1}^{n/2}j_{i1} \leq \sum_{i=1}^{n/2} (u_{i1} - 1) 
\leq q - n/2,  
\]
so that $n/2 \leq 1$, and $n \leq 2$, a contradiction that completes the proof.
\end{proof}

\begin{rmk}\label{exceptionalcase}
Consider the exceptional case to Theorem \ref{frobformgeq4}: $f=x_1^qx_2+x_2^qx_3\in R=\kk[x_1,x_2,x_3]$ and $P=(x_1,x_2)$.
By the Cohen structure theorem, $\widehat{R_P}\cong \kk(x_3)\psl x_1,x_2\psr $, and $H^2_{P\widehat{R_P}}(\widehat{R_P})_{s,f^{p-1}}$ is spanned by $x_1^{-q}x_2^{-1}$.
Using analogous arguments to those in Subsection \ref{exppropersub}, one can show that $\bigcup_{t\geq 1} (x_1^q,x_2)^{[p^t]}\cdot \frac{1}{f^{p^t}}$ is a proper $\dkr$-submodule of $R_f$.
Note further that $f$ is reducible, as are both the nondegenerate Frobenius forms in two variables.
\end{rmk}

\subsection{Irreducibility of Frobenius forms}\label{FFirred}
\numberwithin{equation}{subsection}

In this section, we show that every nondegenerate Frobenius form in at least four variables is irreducible.
An affirmative answer to Question \ref{dlquestion}, this result, and Theorem \ref{frobformgeq4} together would imply that for a nondegenerate Frobenius form $f\in R=\kk[x_1,\ldots,x_n]$, where $n\geq 4$, $H^1_{(f)}(R)$ is a simple $\dkr$-module.
Our proof of irreducibility uses the following generalized Eisenstein criterion.

\begin{rmk}[{\cite[Theorem 1]{W66}}]\label{geneis}
Suppose $f\in \kk[x_1,\ldots,x_n]$ is a polynomial defined over a finite field $\kk$.
Suppose further that for some $1\leq i\leq n$, $f$ is a polynomial of degree $d\leq |\kk|$ in $x_i$ with coefficients in $\kk[x_1,\ldots,\widehat{x_i},\ldots, x_n]$.
For each $0\leq r\leq d$, let $f_r$ denote the coefficient of $x_i^r$ in $f$.
Lastly, suppose there exists $g\in \kk[x_1,\ldots,\widehat{x_i},\ldots,x_n]$ such that
\begin{enumerate}
\item $g$ is absolutely irreducible (i.e., irreducible over $\overline{\kk}$),
\item $g$ does not divide $f_d$,
\item $g$ divides $f_r$ for each $0\leq r\leq d-1$, and
\item $g^2$ does not divide $f_0$.
\end{enumerate}
Then $f$ is absolutely irreducible.
\end{rmk}

\begin{example}\label{irr3var}
 Frobenius form $f=x_1^qx_2+x_3^{q+1}\in \kk[x_1,x_2,x_3]$ is irreducible.
Indeed, in the notation of Remark \ref{geneis}, we can take $i=3$ and $g=x_2$.
\end{example}

\begin{theorem}
If $n\geq 4$, then every nondegenerate Frobenius form $f\in \kk[x_1,\ldots,x_n]$ is irreducible.
\end{theorem}
\begin{proof}
Without loss of generality, assume that $f$ is in standard form.
Then since all of the coefficients of $f$ are 1, we can work over a finite subfield $\mathbb{F}\subseteq\kk$ of sufficiently large cardinality, so that Remark \ref{geneis} applies.

We proceed by induction on $n\geq4$.
For the case that $n=4$, observe that are $5$ distinct partitions of $4$, and 
the diagonal polynomial $x_1^{q+1}+x_2^{q+1}+x_3^{q+1}+x_4^{q+1}$, which corresponds to the partition $1+1+1+1$, is irreducible by Lemma \ref{factors}.
We also see that each of the polynomials $x_1^qx_2+x_2^qx_3+x_3^qx_4$, $x_1^qx_2+x_2^qx_3+x_4^{q+1}$, and $x_1^qx_2+x_3^qx_4$--corresponding to the partitions $4$, $3+1$, and $2+2$, respectively--is irreducible by taking $i=4$ and $g=x_2$ in \cite[Theorem 1]{W66}.
Lastly, $x_1^qx_2+x_3^{q+1}+x_4^{q+1}$ is irreducible by instead taking $i=4$ and $g=x_1^qx_2+x_3^{q+1}$, which is itself irreducible by Example \ref{irr3var}.

Now suppose that $n\geq 5$, and fix a partition $\lambda$ of $5$.
If this last part of $\lambda$ is $1$, $f=h+x_n^{q+1}$ for some nondegenerate Frobenius form $h \in \kk[x_1,\ldots,x_{n-1}]$. Since $n-1\geq 4$, $h$ is irreducible by the inductive hypothesis, so $f$ is also irreducible by \cite[Theorem 1]{W66}.

If, instead, the last part of the partition is at least $2$, then $f=h+x_{n-1}^qx_n$, with $h$ a nondegenerate Frobenius form in $\kk[x_1,\ldots,x_{n-1}]$, so that $h$ is irreducible by the inductive hypothesis.
Since $h$ is in standard form and $n-1\geq 4$, $x_{n-1}$ does not divide $h$, so $h\nmid x_{n-1}^q$.
This completes the inductive step, as $f$ is irreducible by \cite[Theorem 1]{W66}.
\end{proof}

Piecing together the results of Subsections \ref{FFstab} and \ref{FFirred}, we note the following result.

\begin{corollary}
Consider a nondegenerate Frobenius form $f\in R=\kk[x_1,\ldots,x_n]$, where $n\geq 2$, and set $A=R/(f)$.
The Frobenius stable dimension of $H^{n-1-\dim(R/P)}_{P\widehat{A_P}}(\widehat{A_P})$ is zero for each $P\in\sing(f)$ if and only if $f$ is absolutely irreducible.
\end{corollary}

\section*{Acknowledgements}
The authors are grateful for valuable conversations with Linquan Ma related to the work herein. 
The authors were partially supported by NSF CAREER award DMS-1945611, and the first author also by the University of Kansas through a Graduate School Summer Research Scholarship and the 
Paul F. Conrad Graduate Scholarship.

\printbibliography

@article {KMSZ,
    AUTHOR = {Katzman, Mordechai and Ma, Linquan and Smirnov, Ilya and
              Zhang, Wenliang},
     TITLE = {{$D$}-module and {$F$}-module length of local cohomology
              modules},
   JOURNAL = {Trans. Amer. Math. Soc.},
  FJOURNAL = {Transactions of the American Mathematical Society},
    VOLUME = {370},
      YEAR = {2018},
    NUMBER = {12},
     PAGES = {8551--8580},
      ISSN = {0002-9947,1088-6850},
   MRCLASS = {13D45 (13A35 13C60)},
  MRNUMBER = {3864387},
MRREVIEWER = {Quy Pham Hung},
       DOI = {10.1090/tran/7266},
       URL = {https://doi.org/10.1090/tran/7266},
}

@article {L97,
    AUTHOR = {Lyubeznik, Gennady},
     TITLE = {{$F$}-modules: applications to local cohomology and
              {$D$}-modules in characteristic {$p>0$}},
   JOURNAL = {J. Reine Angew. Math.},
  FJOURNAL = {Journal f\"ur die Reine und Angewandte Mathematik. [Crelle's
              Journal]},
    VOLUME = {491},
      YEAR = {1997},
     PAGES = {65--130},
      ISSN = {0075-4102,1435-5345},
   MRCLASS = {13A35 (13D45)},
  MRNUMBER = {1476089},
MRREVIEWER = {Rodney\ Y.\ Sharp},
       DOI = {10.1515/crll.1997.491.65},
       URL = {https://doi.org/10.1515/crll.1997.491.65},
}

@article {HS93,
    AUTHOR = {Huneke, Craig L. and Sharp, Rodney Y.},
     TITLE = {Bass numbers of local cohomology modules},
   JOURNAL = {Trans. Amer. Math. Soc.},
  FJOURNAL = {Transactions of the American Mathematical Society},
    VOLUME = {339},
      YEAR = {1993},
    NUMBER = {2},
     PAGES = {765--779},
      ISSN = {0002-9947,1088-6850},
   MRCLASS = {13D45},
  MRNUMBER = {1124167},
MRREVIEWER = {Gennady\ Lyubeznik},
       DOI = {10.2307/2154297},
       URL = {https://doi.org/10.2307/2154297},
}

@article {AMBL05,
    AUTHOR = {\`Alvarez{-}Montaner, Josep and Blickle, Manuel and Lyubeznik,
              Gennady},
     TITLE = {Generators of {$D$}-modules in positive characteristic},
   JOURNAL = {Math. Res. Lett.},
  FJOURNAL = {Mathematical Research Letters},
    VOLUME = {12},
      YEAR = {2005},
    NUMBER = {4},
     PAGES = {459--473},
      ISSN = {1073-2780},
   MRCLASS = {13N10},
  MRNUMBER = {2155224},
       DOI = {10.4310/MRL.2005.v12.n4.a2},
       URL = {https://doi.org/10.4310/MRL.2005.v12.n4.a2},
}

@incollection {MTW05,
    AUTHOR = {Musta\c{t}\u{a} , Mircea and Takagi, Shunsuke and Watanabe,
              Kei-ichi},
     TITLE = {F-thresholds and {B}ernstein-{S}ato polynomials},
 BOOKTITLE = {European {C}ongress of {M}athematics},
     PAGES = {341--364},
 PUBLISHER = {Eur. Math. Soc., Z\"urich},
      YEAR = {2005},
      ISBN = {3-03719-009-4},
   MRCLASS = {13A35 (14B05)},
  MRNUMBER = {2185754},
MRREVIEWER = {Karen\ E.\ Smith},
}

@article {HS77,
    AUTHOR = {Hartshorne, Robin and Speiser, Robert},
     TITLE = {Local cohomological dimension in characteristic {$p$}},
   JOURNAL = {Ann. of Math. (2)},
  FJOURNAL = {Annals of Mathematics. Second Series},
    VOLUME = {105},
      YEAR = {1977},
    NUMBER = {1},
     PAGES = {45--79},
      ISSN = {0003-486X},
   MRCLASS = {14B15 (14M10)},
  MRNUMBER = {441962},
MRREVIEWER = {G.\ Horrocks},
       DOI = {10.2307/1971025},
       URL = {https://doi.org/10.2307/1971025},
}

@article{Dic02,
    author = {Dickson, L.E.},
    title = {Theorems on the residues of multinomial coefficients with respect to a prime modulus},
    journal = {Quarterly Journal of Pure and Applied Mathematics},
    year = {1902},
    volume = {33},
    pages = {378--384}
}

@article{Luc78,
    author = {Lucas, Edouard},
    title = {Theorie des Fonctions Numeriques Simplement Periodiques},
    journal = {Amer. J. Math.},
    year = {1878}
}

@article{W66,
    title={Eisenstein’s Criteria for Absolute Irreducibility Over a Finite Field},
    volume={9},
    DOI={10.4153/CMB-1966-071-1},
    number={5},
    journal={Canadian Mathematical Bulletin},
    author={Williams, Kenneth S.},
    year={1966},
    pages={575–580}
}

@article {Her15,
    AUTHOR = {Hern\'andez, Daniel J.},
     TITLE = {{$F$}-invariants of diagonal hypersurfaces},
   JOURNAL = {Proc. Amer. Math. Soc.},
  FJOURNAL = {Proceedings of the American Mathematical Society},
    VOLUME = {143},
      YEAR = {2015},
    NUMBER = {1},
     PAGES = {87--104},
      ISSN = {0002-9939,1088-6826},
   MRCLASS = {13A35 (14F18)},
  MRNUMBER = {3272734},
MRREVIEWER = {Karl\ Schwede},
       DOI = {10.1090/S0002-9939-2014-12260-X},
       URL = {https://doi.org/10.1090/S0002-9939-2014-12260-X},
}

@article {KKPetc,
    AUTHOR = {Kadyrsizova, Zhibek and Kenkel, Jennifer and Page, Janet and
              Singh, Jyoti and Smith, Karen E. and Vraciu, Adela and Witt,
              Emily E.},
     TITLE = {Lower bounds on the {$F$}-pure threshold and extremal
              singularities},
   JOURNAL = {Trans. Amer. Math. Soc. Ser. B},
  FJOURNAL = {Transactions of the American Mathematical Society. Series B},
    VOLUME = {9},
      YEAR = {2022},
     PAGES = {977--1005},
      ISSN = {2330-0000},
   MRCLASS = {13A35},
  MRNUMBER = {4498775},
MRREVIEWER = {Geoffrey\ D.\ Dietz},
       DOI = {10.1090/btran/106},
       URL = {https://doi.org/10.1090/btran/106},
}

@book{MaPol,
title = {$F$-singularities: a commutative algebra approach},
author = {Ma, Linquan and Polstra, Thomas},
url = {https://www.math.purdue.edu/~ma326/F-singularitiesBook.pdf},
year = {Published online 2025},
}

@article {Bit20,
    AUTHOR = {Bitoun, Thomas},
     TITLE = {Length of local cohomology in positive characteristic and
              ordinarity},
   JOURNAL = {Int. Math. Res. Not. IMRN},
  FJOURNAL = {International Mathematics Research Notices. IMRN},
      YEAR = {2020},
    NUMBER = {7},
     PAGES = {1921--1932},
      ISSN = {1073-7928,1687-0247},
   MRCLASS = {14B05 (13A35 13N15 14G17)},
  MRNUMBER = {4089437},
MRREVIEWER = {Ana\ Bravo},
       DOI = {10.1093/imrn/rny058},
       URL = {https://doi.org/10.1093/imrn/rny058},
}

@article {Ma14,
    AUTHOR = {Ma, Linquan},
     TITLE = {The category of {$F$}-modules has finite global dimension},
   JOURNAL = {J. Algebra},
  FJOURNAL = {Journal of Algebra},
    VOLUME = {402},
      YEAR = {2014},
     PAGES = {1--20},
      ISSN = {0021-8693,1090-266X},
   MRCLASS = {13A35 (13C15 13D05)},
  MRNUMBER = {3160413},
MRREVIEWER = {Toma\ Albu},
       DOI = {10.1016/j.jalgebra.2013.12.008},
       URL = {https://doi.org/10.1016/j.jalgebra.2013.12.008},
}

@article {MR1654786,
    AUTHOR = {Chambert-Loir, Antoine},
     TITLE = {Cohomologie cristalline: un survol},
   JOURNAL = {Exposition. Math.},
  FJOURNAL = {Expositiones Mathematicae. International Journal},
    VOLUME = {16},
      YEAR = {1998},
    NUMBER = {4},
     PAGES = {333--382},
      ISSN = {0723-0869},
   MRCLASS = {14F30 (14F40 14G10)},
  MRNUMBER = {1654786},
MRREVIEWER = {Adolfo\ Quir\'os},
}

@article{Page_Ryan_Smith_2026, 
	title={Smooth surfaces with maximally many lines}, 
	volume={14}, 
	DOI={10.1017/fms.2026.10243}, 
	journal={Forum of Mathematics, Sigma}, 
	author={Page, Janet and Ryan, Tim and Smith, Karen E.}, 
	year={2026}, 	
	pages={e113},
}

@article{BROSOWSKY2024376,
title = {Geometry of smooth extremal surfaces},
journal = {Journal of Algebra},
volume = {646},
pages = {376-411},
year = {2024},
issn = {0021-8693},
doi = {https://doi.org/10.1016/j.jalgebra.2024.02.003},
url = {https://www.sciencedirect.com/science/article/pii/S0021869324000656},
author = {Anna Brosowsky and Janet Page and Tim Ryan and Karen E. Smith},
}

@article {MR4302160,
    AUTHOR = {Kadyrsizova, Zhibek and Kenkel, Jennifer and Page, Janet and
              Singh, Jyoti and Smith, Karen E. and Vraciu, Adela and Witt,
              Emily E.},
     TITLE = {Cubic surfaces of characteristic two},
   JOURNAL = {Trans. Amer. Math. Soc.},
  FJOURNAL = {Transactions of the American Mathematical Society},
    VOLUME = {374},
      YEAR = {2021},
    NUMBER = {9},
     PAGES = {6251--6267},
      ISSN = {0002-9947,1088-6850},
   MRCLASS = {14G17 (13A35 14J26)},
  MRNUMBER = {4302160},
MRREVIEWER = {Matteo\ Bonini},
       DOI = {10.1090/tran/8341},
       URL = {https://doi.org/10.1090/tran/8341},
}

@article {DMP24,
    AUTHOR = {Dao, Hailong and Maddox, Kyle and Pandey, Vaibhav},
     TITLE = {Counting geometric branches via the {F}robenius map and
              {$F$}-nilpotent singularities},
   JOURNAL = {Nagoya Math. J.},
  FJOURNAL = {Nagoya Mathematical Journal},
    VOLUME = {255},
      YEAR = {2024},
     PAGES = {724--741},
      ISSN = {0027-7630,2152-6842},
   MRCLASS = {13A35 (13B40 13D45)},
  MRNUMBER = {4806273},
MRREVIEWER = {Geoffrey\ D.\ Dietz},
       DOI = {10.1017/nmj.2024.4},
       URL = {https://doi.org/10.1017/nmj.2024.4},
}
\end{document}